\documentclass[11pt,a4paper]{article}
\usepackage[margin=27mm,headheight=15pt,headsep=8mm,footskip=13mm]{geometry}
\usepackage{amsmath,amsthm,amssymb,mathtools}
\usepackage{booktabs,enumitem,microtype,fancyhdr,xcolor}

\usepackage{amsthm}

\usepackage{indentfirst}
\usepackage[unicode,hidelinks,pdfdisplaydoctitle=true,
pdftitle={Long unsplittable minimal zero-sum sequences over cyclic groups},
pdfsubject={Classification and length spectra above a quarter of the group order}]{hyperref}
\setlist{topsep=5pt,itemsep=4pt,parsep=2pt,leftmargin=*}
\setlist[enumerate,1]{label=(\roman*),ref=\roman*,font=\normalfont,
    leftmargin=4em,labelsep=0.5em}
\newcommand{\partno}[1]{\textup{(\ref{#1})}}
\newcounter{proofcase}[subsection]
\newcommand{\caseheading}{\refstepcounter{proofcase}Case~\theproofcase.}
\newcounter{searchstep}[subsection]

\newtheorem{theorem}{Theorem}[section]
\newtheorem{lemma}[theorem]{Lemma}
\newtheorem{proposition}[theorem]{Proposition}
\newtheorem{corollary}[theorem]{Corollary}
\numberwithin{equation}{section}

\newtheorem{definition}[theorem]{Definition}
\DeclareMathOperator{\ord}{ord}
\DeclareMathOperator{\supp}{supp}
\newcommand{\Z}{\mathbb Z}
\newcommand{\Sig}{\Sigma_0}

\newcommand{\ceil}[1]{\left\lceil #1\right\rceil}
\newcommand{\abs}[1]{\lvert #1\rvert}

\newcommand{\family}[1]{\textup{(\ref{fam:#1})}}

\begin{document}

\baselineskip=19pt

 \title{A further characterization of long unsplittable
		minimal zero-sum sequences over cyclic groups}
\author{Shijie Yuan$^a$, Pingzhi Yuan$^a$$^*$ \\
	\small \it  $^a$School of Mathematical Sciences, South China Normal University, \\
	\small \it  Guangzhou, 510631, P. R. China\\
}
\date{}
\maketitle

\begin{abstract}
	Let $G$ be a cyclic group of order $n$ and let $S$ be a minimal zero-sum sequence over $G$. An element $g\in\supp(S)$
	is called unsplittable in $S$ if there do not exist $x,y\in G$ such that $g=x+y$ and $Sg^{-1}xy$ is also a minimal zero-sum sequence. The sequence $S$ is called
	unsplittable sequence if every element of $\supp(S)$ is unsplittable in $S$.
	
	In this paper, we completely characterize all unsplittable minimal zero-sum sequences $S$ over $G$ with $|S|>\lfloor n/4\rfloor+4$. We prove that every such sequence has at most five distinct terms and determine all possible
	lengths for each support size and each group order.
	Furthermore, we establish sharp lower bounds for the maximum
	multiplicity of a term in $S$ in terms of its length and support size, and give a necessary and sufficient condition for the realizability of the parameters in our characterization.
	
\end{abstract}

\section{Introduction}\label{sec:classification}

Let $\mathbb{Z}$ denote the set of integers, $\mathbb{N}$
the set of positive integers and
$\mathbb{N}_0=\mathbb{N}\cup\{0\}$ the set of nonnegative
integers. For $a,b\in\mathbb{Z}$, we write
$[a,b]=\{x\in\mathbb{Z}\mid a\le x\le b\}$.

Let $G$ be an additively written finite abelian group and
let $C_n$ denote the cyclic group of order $n$.
For $g\in G$, let $\ord(g)$ denote the order of $g$.
For $a,b\in\mathbb{Z}$ and $g\in G$, we write
$[a,b]g=\{kg\mid k\in[a,b]\}$.

We consider sequences over $G$ as elements of the free
abelian monoid $\mathcal{F}(G)$ with basis $G$.
Thus, a sequence $S$ over $G$ can be written in the form
\[
S=g_1\cdot\ldots\cdot g_\ell
=\prod_{g\in G}g^{\mathsf{v}_g(S)},
\]
where $\ell\in\mathbb{N}_0$, $g_1,\ldots,g_\ell\in G$
and $\mathsf{v}_g(S)\in\mathbb{N}_0$ denotes the multiplicity
of $g$ in $S$. The identity element of $\mathcal{F}(G)$
is called the \emph{empty sequence} and is denoted by $1$.

We denote the length of $S$ by
$|S|=\ell=\sum_{g\in G}\mathsf{v}_g(S)$,
the support of $S$ by
$\supp(S)=\{g\in G\mid\mathsf{v}_g(S)>0\}$,
the maximum multiplicity of $S$ by
$\mathsf{h}(S)=\max\{\mathsf{v}_g(S)\mid g\in G\}$,
and the sum of $S$ by
$\sigma(S)=g_1+\cdots+g_\ell
=\sum_{g\in G}\mathsf{v}_g(S)g$.

A sequence $T$ is called a \emph{subsequence} of $S$,
denoted by $T\mid S$, if
$\mathsf{v}_g(T)\leq\mathsf{v}_g(S)$ for all $g\in G$.
If $T\mid S$ and $T\neq S$, then $T$ is called
a \emph{proper subsequence} of $S$.
For $T\mid S$, we denote by $ST^{-1}$ the
complementary subsequence obtained by deleting
the terms of $T$ from $S$.
In particular, for $a\in G$, the notation $a\mid S$
means that $\mathsf{v}_a(S)\geq1$.

We denote by $\Sigma(S)=\{\sigma(T)\mid T\mid S,\ T\neq1\}$ the set of all nonempty subsequence sums of $S$
and write $\Sig(S)=\Sigma(S)\cup\{0\}$.
Thus $\Sig(S)$ is the set of all subsequence sums
of $S$, including the empty sum.

A sequence $S$ is called a \emph{zero-sum sequence}
if $\sigma(S)=0$ and a \emph{zero-sum-free sequence}
if $0\notin\Sigma(S)$.
A nonempty zero-sum sequence $S$ is called a
\emph{minimal zero-sum sequence} if every proper
subsequence of $S$ is zero-sum-free.

Let $S$ be a minimal zero-sum sequence over $G$.
An element $g\in\supp(S)$ is called \emph{splittable}
in $S$ if there exist $x,y\in G$ such that $g=x+y$
and $Sg^{-1}xy$ is also a minimal zero-sum sequence.
Otherwise, $g$ is called \emph{unsplittable} in $S$.

If every element of $\supp(S)$ is unsplittable in $S$,
then $S$ is called an \emph{unsplittable minimal
	zero-sum sequence}.

Zero-sum problems constitute an important area of research
in additive combinatorics. One of the fundamental inverse
problems is to determine the structure of minimal zero-sum
sequences of prescribed length over finite abelian groups.
For a finite cyclic group $C_n$, the length of a minimal
zero-sum sequence plays an important role in determining
its structure. As the lower bound on the length decreases,
the possible supports, multiplicities of terms and algebraic
relations among them become increasingly complicated.

The study of unsplittable minimal zero-sum sequences
provides an important approach to understanding the
structure of minimal zero-sum sequences in general.
Indeed, each splitting operation increases the length
of a minimal zero-sum sequence by one.
Since every minimal zero-sum sequence over $C_n$ has
length at most $n$, repeated application of the splitting operation eventually yields an unsplittable minimal
zero-sum sequence. Consequently, the structural characterization of
unsplittable minimal zero-sum sequences is of particular interest in the study of inverse zero-sum problems.

Significant progress has been made in determining the structure of long unsplittable minimal zero-sum sequences over finite cyclic groups.

It follows from the results obtained independently
by Yuan~\cite{Yuan} and Savchev and Chen~\cite{SC07}
in 2007 that every unsplittable minimal zero-sum
sequence $S$ over $C_n$, where $n\geq8$, satisfying
$|S|\geq\lfloor n/2\rfloor+2$
is of the form $S=g^n$ for some generator $g$ of $C_n$. In 2010, Xia and Yuan~\cite{XY} determined the structure of unsplittable minimal zero-sum sequences of length $\lfloor n/2\rfloor+1$ for $n\geq8$. In 2016, Yuan and Li~\cite{YL} determined the structure of nonconstant unsplittable minimal zero-sum sequences of length at least $\lfloor n/3\rfloor+8$ over $C_n$, provided that $n>20{,}585$ and the least prime divisor of $n$ is greater than $13$. In the same year, Zeng, Yuan and Li~\cite{ZYL}
improved the lower bound on the length to
$\lfloor n/3\rfloor+3$. They proved that if $G$ is a finite abelian group of odd order $n\geq9$ and $S$ is an unsplittable minimal zero-sum sequence over $G$ satisfying $|S|\geq\lfloor n/3\rfloor+3$,
then $G$ is cyclic and $S$ has one of two explicitly
determined forms. In particular, $|\operatorname{supp}(S)|\in\{1,3\}$. In 2017, Savchev and Chen~\cite{SC} further
characterized unsplittable minimal zero-sum sequences over cyclic groups $C_n$ of arbitrary order $n\geq10$ with lengths in the range
$\lfloor n/3\rfloor+3\leq|S|\leq\lfloor n/2\rfloor+1$. In particular, every such sequence admits a representation of the form $S=a^pb^q(b-sa)$, where $a,b\in C_n$ and the parameters $p,q,s$ satisfy certain arithmetic conditions. In 2022, Chen~\cite{Chen22} introduced the notion of admissible sequences and characterized
unsplittable minimal zero-sum sequences belonging
to this class without imposing any restriction
on their lengths.

However, as shown in~\cite[Example~5.1]{ZYL},
the preceding structural characterization for odd
orders no longer holds in general when the lower
bound on the length is reduced to
$\lfloor n/3\rfloor+2$.
Moreover, unsplittable minimal zero-sum sequences
with four or five distinct terms may occur below
the previously considered length threshold.

This naturally raises the following question:
Can one obtain a complete structural characterization
of unsplittable minimal zero-sum sequences under
a weaker length condition?

Motivated by the above results, in this paper
we investigate the structure of unsplittable minimal
zero-sum sequences $S$ over a finite cyclic group
$C_n$ satisfying $|S|>\lfloor n/4\rfloor+4$.
We give a complete characterization of such sequences
and show that $|\operatorname{supp}(S)|\in\{1,3,4,5\}$.
Furthermore, for each possible support size,
we determine the possible lengths and establish
sharp lower bounds on the maximum multiplicity.

We now state our main result.

\begin{theorem}\label{thm:main}
Let $S$ be a sequence over $C_n$, $n\ge2$, with
$|S|>\lfloor n/4\rfloor+4$.
Then $S$ is an unsplittable minimal zero-sum sequence if and only if $\sigma(S)=0$,
$\langle\supp(S)\rangle=C_n$ and one of the following holds.
All parameters except group elements are integers.
\begin{enumerate}[label=(\Alph*),ref=\Alph*,font=\normalfont\bfseries]
\item\label{fam:A} $S=g^n$ for a generator $g$ of $C_n$.

\item\label{fam:B} $S=a^H b^q c^r$, where $a,b,c$ are pairwise distinct, $H\ge q\ge r$ and $r\in\{1,2\}$.
For some $1\le p\le q$, $1\le t\le r$ and $1\le u\le H$
with $pr\le4$,
\begin{align}
a&=pb+tc,\qquad b=ua+(r+1-t)c,\label{eq:Brel}\\
n&=(pH+q)(r+1-t)+tH+(tq-pr)u+r.\label{eq:Border}
\end{align}

\item\label{fam:C} For $q\ge1$, $w\ge0$ and $1\le u\le v\le H$,
\begin{equation}\label{eq:C}
S=a^H b^q(b-ua)(b-va)\bigl((v+1)a-b\bigr)^w,
\end{equation}
where $u<v$ if $w=0$, and $v<H$ if $w>0$. Moreover,
\begin{align}
3b&=(u+v+1)a,\label{eq:Crel}\\
n&=3(H+1)+(q-1)(u+v+1)+w(2v+2-u).\label{eq:Corder}
\end{align}
\end{enumerate}
In \family{C}, the support has size five if $u<v$ and $w>0$,
and size four otherwise. The exponent $H$ need not be the largest
multiplicity in this family.
\end{theorem}

\begin{corollary}\label{cor:length}
    Let $S$ be an unsplittable minimal zero-sum sequence
    over a cyclic group $C_n$ satisfying $|S|>\lfloor n/4\rfloor+4$.
    Then the following statements hold.

    \begin{enumerate}
        \item\label{len:one} If $|\supp(S)|=1$, then
        $|S|=n$, where $n\geq6$.

        \item\label{len:three} If $|\supp(S)|=3$, then
        $\lfloor n/4\rfloor+5\le |S|\le \lfloor n/2\rfloor+1$.

        \item\label{len:four} If $|\supp(S)|=4$, then
        $\lfloor n/4\rfloor+5\le |S|\le \lfloor n/3\rfloor+2$.

        \item\label{len:five} If $|\supp(S)|=5$, then
        $\lfloor n/4\rfloor+5\le |S|\le \lfloor(n+4)/3\rfloor$.
    \end{enumerate}

For each fixed $n$, every integer in each of the indicated ranges
is attained with the corresponding support size. A range is empty
if its lower endpoint exceeds its upper endpoint.
The least possible orders in cases \partno{len:one}\textendash{}\partno{len:five}
are $6$, $14$, $27$ and $35$, respectively.
\end{corollary}

\begin{corollary}
    \label{cor:original-height}
Fix a length $\ell$ and let $S$ be an unsplittable minimal zero-sum
sequence of length $\ell$ over $C_n$ satisfying $|S|>\lfloor n/4\rfloor+4$.
Then the following bounds hold.

    \begin{enumerate}
        \item\label{height:one} If $|\supp(S)|=1$, then$ \mathsf{h}(S)=\ell,\qquad \ell\geq6$.
        
 \item\label{height:three} If $|\supp(S)|=3$, then
        $\mathsf{h}(S)\geq
        \begin{cases}
            \displaystyle
            \left\lceil\frac{\ell-1}{2}\right\rceil,
            & \text{if }8\leq\ell\leq10,\\[8pt]
            \displaystyle
            \left\lceil\frac{\ell-2}{2}\right\rceil,
            & \text{if }\ell\geq11.
        \end{cases}
        $

        \item\label{height:four} If $|\supp(S)|=4$, then
        $
        \mathsf{h}(S)\geq
        \left\lceil\frac{\ell-2}{3}\right\rceil,
        \qquad \ell\geq11.
        $

        \item\label{height:five} If $|\supp(S)|=5$, then
        $
        \mathsf{h}(S)\geq
        \max\left\{9,
        \left\lceil\frac{\ell+6}{3}\right\rceil
        \right\},
        \qquad \ell\geq13.
        $
    \end{enumerate}

For each support size and every length $\ell$ in the indicated
range, equality holds for some order $n$ and some sequence $S$
with that support size.
\end{corollary}

\noindent\textbf{Organization of the paper.}
Section~\ref{sec:reduction} introduces the notation and
preliminary results, including the replacement operation.
Section~\ref{sec:three} characterizes unsplittable minimal
zero-sum sequences with three distinct terms and establishes
\family{B} of Theorem~\ref{thm:main}.
Section~\ref{sec:pair} establishes a structural restriction
on pairs of terms in the terminal sequence.
Section~\ref{sec:shape} determines the structure of the
terminal sequence and proves the sufficiency of the conditions
in \family{C}.
Finally, Section~\ref{sec:return} completes the proof of
Theorem~\ref{thm:main}, establishes a criterion for the
realizability of the parameters, proves
Corollaries~\ref{cor:length} and~\ref{cor:original-height},
and compares our results with Chen's characterization
of admissible sequences.

\section{Preliminaries and reduction to terminal sequences}
\label{sec:reduction}
Throughout this section $G$ is a finite abelian group of order $n$
unless otherwise specified. 

\begin{lemma}\textup{\cite[Theorems 2.1, 2.3 and 2.4]{Stanley}}\label{lem:index}
Let $A$ be a nonsingular $k\times k$ integer matrix, and let
$\Lambda$ be the subgroup of $\Z^k$ generated by its rows.
Then $[\Z^k:\Lambda]=|\det A|$.
\end{lemma}

For the cyclic versions of the next two lemmas, see Xia and
Yuan~\cite[Lemma~2.14]{XY} and Yuan~\cite[Lemma~2.2]{Yuan}, respectively.
\begin{lemma}\label{lem:delete}
\textup{\cite[Lemma~2.4]{ZYL}} Let $S$ be a minimal zero-sum sequence in a finite abelian group $G$.
Then an element $a$ in $S$ is unsplittable if and only if
$\Sigma(Sa^{-1})=G\setminus\{0\}$.
Thus $S$ is unsplittable if and only if for every element
$a\in\supp(S)$, we have
$\Sigma(Sa^{-1})=G\setminus\{0\}$.

\end{lemma}

\begin{lemma}\label{lem:short}
\textup{\cite[Lemma~2.3]{ZYL}} Let $S$ be a minimal zero-sum sequence over $G$.
If $a,ta\in\supp(S)$, $2\le t<\ord(a)$ and $ta$ is unsplittable
in $S$, then $t\ge\mathsf{v}_a(S)+2$.
\end{lemma}

\begin{lemma}\label{lem:two}
\textup{\cite[Lemma~2.5]{ZYL}} Let $S$ be a minimal zero-sum sequence over $G$.
If $|\supp(S)|=2$, then $S$ is splittable.
\end{lemma}

\begin{lemma}\label{lem:replace}
\textup{\cite[Lemma~2.7]{ZYL}} Let $S$ be a minimal zero-sum sequence over an abelian group $G$.
Suppose $1\ne T\mid S$, $T\ne S$, and $T'$ is a sequence over $G$ with
$\sigma(T')=\sigma(T)$ and $\Sigma(T')=\Sigma(T)$.
Then $S'=(ST^{-1})T'$ is minimal zero-sum.
Every element of $\supp(ST^{-1})$ that is unsplittable in $S$
remains unsplittable in $S'$.
Therefore, $S'$ is unsplittable whenever $S$ is unsplittable and
$\supp(T')\subseteq\supp(ST^{-1})$.
\end{lemma}

By Lemmas~\ref{lem:delete} and~\ref{lem:two}, every
unsplittable minimal zero-sum sequence $S$ over $G$
satisfies $\langle\supp(S)\rangle=G$ and
$|\supp(S)|\ne2$.

\subsection{Bounds for subsequence sums}\label{sec:subsum-lemmas}
\begin{lemma}\label{lem:blocks}
Let $V=V_1\cdots V_k$ be a factorization over $G$ into nonempty blocks.
\begin{enumerate}
\item\label{blocks:i} \textup{\cite[Lemma~2.1(2)]{Yuan}} If $V$ is zero-sum-free, then
\[
\sum_{i=1}^k\abs{\Sigma(V_i)}\le\abs{\Sigma(V)}.
\]
\item\label{blocks:ii} \textup{\cite[Proposition~2.1]{XY}, \cite[Lemma~2.3]{YL}}
If $V$ is minimal zero-sum, then
\[
\sum_{i=1}^{k-1}\abs{\Sigma(V_i)}
+\abs{\Sigma(V_k)\setminus\{\sigma(V_k)\}}<n.
\]
\end{enumerate}
\end{lemma}

\begin{lemma}\label{lem:rectangle}
\textup{\cite[Lemma~2.9(1)]{ZYL}} Let $x^\alpha y^\beta$ be zero-sum-free, with $x\ne y$ and
$\alpha,\beta\ge1$. Let
$\tau=\min\{j\ge1:jy\in[-\alpha,\alpha]x\}$.
If $\beta<\tau$, then
$
\Sig(x^\alpha y^\beta)
=\bigsqcup_{j=0}^\beta\bigl(jy+[0,\alpha]x\bigr)$,
and
$\abs{\Sigma(x^\alpha y^\beta)}=(\alpha+1)(\beta+1)-1$.

\end{lemma}

\begin{lemma}\label{lem:squarefree}
\textup{\cite[Theorems~1.1 and 1.4, Table~1]{Gao}} Let $V$ be a squarefree zero-sum-free sequence of length $k\ge1$
over a finite abelian group. Then
$\abs{\Sigma(V)}\ge\ceil{k^2/6}$. For $1\le k\le28$ we also have
$\abs{\Sigma(V)}\ge f(k)$, where
\begin{align*}
(f(1),\ldots,f(9))&=(1,3,5,8,13,19,24,30,35),\\
(f(10),\ldots,f(19))&=(41,47,54,61,66,69,71,73,74,80),\\
(f(20),\ldots,f(28))&=(85,91,96,102,108,115,122,127,132).
\end{align*}
\end{lemma}

In what follows, $f$ denotes these explicit lower bounds, with $f(0)=0$ and
$f(k)=\ceil{k^2/6}$ for $k\ge29$. No assertion of optimality for
the entire table is needed.

\subsection{Reversible changes of multiplicity}
\label{sec:moves}
The replacement used in the proof of \cite[Proposition~3.1]{ZYL}
exchanges two copies of one value for several copies of another.
For the return to the original sequence we need a version that
preserves the support and works in both directions.

\begin{lemma}\label{lem:move}
Let $x,y\in G$ be distinct, and let $u,v,p,q$ be positive
integers such that $ux=vy$, $p\ge u$ and $q\ge2v$.
Let $S=x^py^qR$ and $S'=x^{p+u}y^{q-v}R$, where
 $R$ be a sequence over $G$ with $x,y\notin\supp(R)$.
    Then $\supp(S)=\supp(S')$, and
    $S$ is an unsplittable minimal zero-sum sequence if and
    only if $S'$ is an unsplittable minimal zero-sum sequence.
\end{lemma}

\begin{proof}
	
	$p\geq u$, $q\geq2v$, let $C=x^{p-u+1}y^{q-2v+1}R$,
	$U=x^{u-1}y^{2v-1}$ and $U'=x^{2u-1}y^{v-1}$.
	Thus, $CU=S$ and $CU'=S'$, we deduce that $C$ contains at least one copy of $x$ and one copy of $y$, and also contains all the elements of $R$.
	Consequently,
	$
	\operatorname{supp}(C)
	=
	\operatorname{supp}(S)
	=
	\operatorname{supp}(S').
	$
	Since
	$U=x^{u-1}y^{2v-1}$, every subsequence of $U$ can be written in the form$x^iy^j$, where $0\leq i\leq u-1, 0\leq j\leq 2v-1$, and $\Sigma(x^iy^j)=ix+jy$.
	
	When $j<v$, then $0\leq i\leq u-1, 0\leq j\leq v-1$.
	Since $U'=x^{2u-1}y^{v-1}$, we clearly have
	$x^iy^j\mid U'$. Thus, no replacement is needed, and the original subsequence sum $ix+jy$ can be obtained directly from a subsequence of $U'$.
	
	When $j\geq v$, Using $vy=ux$, we obtain
	$ix+jy=(i+u)x+(j-v)y$.
	In other words, we replace $v$ copies of $y$ with $u$ copies of $x$.
	Since $0\leq i\leq u-1$, we have$u\leq i+u\leq 2u-1$.
	Moreover, since $v\leq j\leq 2v-1$, we obtain $0\leq j-v\leq v-1$.
	Therefore, $x^{i+u}y^{j-v}\mid U'$.
	This shows that every nonempty subsequence sum of $U$ can also be obtained as the sum of some nonempty subsequence of $U'$.
	So $\Sigma(U)\subseteq\Sigma(U')$. Similarly, we obtain $\Sigma(U')\subseteq\Sigma(U)$.
	Hence $\Sigma(U)=\Sigma(U')$. Also $\sigma(U')-\sigma(U)=ux-vy=0$.
	Apply Lemma~\ref{lem:replace} now applies in both directions.
\end{proof}

\subsection{Subsequences with sum \texorpdfstring{$a$}{a}}
For a sequence $T$, an \emph{$a$-sum} is a nonempty subsequence
$U\mid T$ with $\sigma(U)=a$. An $a$-sum \emph{through $x$}
is one containing $x$. Savchev and Chen~\cite[Section~6]{SC}
work with sequences without terms of order two and with length in
$[\lfloor n/3\rfloor+3,\lfloor n/2\rfloor+1]$.
The following lemma holds without any restrictions on
the length of the sequence or on the orders of its terms.

\begin{lemma}\label{lem:exchange}
Let $S=a^hT$ be an unsplittable minimal zero-sum sequence over
$C_n$, where $h\geq 1$, $T\neq 1$ and
$a\notin\supp(T)$.
For every $x\mid T$, there exists a subsequence $U\mid T$
such that $x\mid U$ and $\sigma(U)=a$.
Moreover, for every such $U$, the following statements hold.

\begin{enumerate}
\item\label{exchange:i} If $1\ne V\mid U$ and $V\ne U$, then $\sigma(V)\notin[-h,h]a$.
Moreover, $2\leq |U|\leq \left\lfloor\frac{n}{h+1}\right\rfloor$.

\item\label{exchange:ii} If $x\mid U$ and
$y=x-sa\in\supp(T)$
for some integer $1\leq s\leq h$, then
$\mathsf{v}_y(U)=\mathsf{v}_y(T)$.
\end{enumerate}
\end{lemma}

\begin{proof}
Since $S=a^hT$ is a minimal zero-sum sequence and $T\ne 1$, we have $h<\ord(a)$. For any $x\mid T$, by Lemma~\ref{lem:delete}, we have
$\Sigma(Sx^{-1})=C_n\setminus\{0\}$.
Hence there exists a subsequence $U'\mid Sx^{-1}$ such that $\sigma(U')=-a$.
Let $U=S(U')^{-1}$. Then $x\mid U$ and
$\sigma(U)=\sigma(S)-\sigma(U')=a$. If $a\mid U$, then $Ua^{-1}$ is a nonempty proper
zero-sum subsequence of $S$ containing $x$, a contradiction. Thus $U\mid T$.\\
 (i) Let $V$ be a nonempty proper subsequence of $U$.
Suppose that $\sigma(V)=ja$ for some integer $j$ with
$-h\leq j\leq h$. If $-h\leq j\leq 0$, then $a^{-j}V\mid S$ and $\sigma(a^{-j}V)=-ja+\sigma(V)=0$. Thus $a^{-j}V$ is a nonempty proper zero-sum subsequence
of $S$, a contradiction. If $1\leq j\leq h$, then $a^{j-1}UV^{-1}\mid S$ and
$
\begin{aligned}
\sigma(a^{j-1}UV^{-1})
=(j-1)a+\sigma(U)-\sigma(V)
=0.
\end{aligned}
$
Since $V\ne U$, it follows that $a^{j-1}UV^{-1}$ is a
nonempty proper zero-sum subsequence of $S$,
again a contradiction.
Therefore,
$\sigma(V)\notin[-h,h]a$. Now write $U=x_1\cdots x_k$, where $k=|U|$, and let
$p_0=0$, $p_i=\sum_{j=1}^{i}x_j for 1\leq i\leq k-1$.
We claim that the sets
$p_i+[0,h]a$($0\leq i\leq k-1$)
are pairwise disjoint. Suppose otherwise. Then there exist integers
$0\leq i<j\leq k-1$ and $0\leq s,t\leq h$ such that
$p_i+sa=p_j+ta$.
It follows that
$
\begin{aligned}
\sigma(x_{i+1}\cdots x_j)
=p_j-p_i
=(s-t)a
\in[-h,h]a.
\end{aligned}
$
Since $x_{i+1}\cdots x_j$ is a nonempty proper
subsequence of $U$, this contradicts the preceding result.
Hence the claim follows. Since $h<\ord(a)$, we have $|[0,h]a|=h+1$.
Therefore,
$
\begin{aligned}
n
&\geq\left|\bigcup_{i=0}^{k-1}
\bigl(p_i+[0,h]a\bigr)\right|
=k(h+1)
=|U|(h+1).
\end{aligned}
$
Thus $|U|\leq\left\lfloor\frac{n}{h+1}\right\rfloor$. Moreover, since $a\notin\supp(T)$,
$U\mid T$ and $\sigma(U)=a$, we have $|U|\geq 2$.
Therefore, $
2\leq |U|\leq\left\lfloor\frac{n}{h+1}\right\rfloor$.

\medskip
\noindent
\partno{exchange:ii} Let $x\mid U$ and suppose that
$y=x-sa\in\supp(T)$ for some integer
$s$ with $1\leq s\leq h$. Suppose that $\mathsf{v}_y(U)<\mathsf{v}_y(T)$.
Then $y\mid TU^{-1}$, and hence $Ux^{-1}y\mid T$.
Since $0\leq s-1<h$, we have $a^{s-1}Ux^{-1}y\mid S$.

Moreover,
$
\begin{aligned}
\sigma(a^{s-1}Ux^{-1}y)
=(s-1)a+\sigma(U)-x+y=0.
\end{aligned}
$
Thus $a^{s-1}Ux^{-1}y$ is a nonempty proper
zero-sum subsequence of $S$, contradicting the minimality
of $S$. Therefore, $\mathsf{v}_y(U)=\mathsf{v}_y(T)$.

\end{proof}

\subsection{Reduction and notation}
\label{sec:terminal}

From now on, let $G=C_n$ and let $S$ be an unsplittable
minimal zero-sum sequence over $G$ satisfying
$|S|>\lfloor n/4\rfloor+4$.

Starting from $S$, we repeatedly apply Lemma~\ref{lem:move}
whenever the replacement increases the length of the
sequence or leaves its length unchanged while increasing
its maximum multiplicity.

Since the length of a minimal zero-sum sequence over
$C_n$ is at most $n$, the length can increase only
finitely many times. Moreover, whenever the length
remains unchanged, each replacement strictly increases
the maximum multiplicity, which is also bounded by $n$.
Hence the replacement process terminates after
finitely many steps.

\begin{definition}
	Let $S$ be an unsplittable minimal zero-sum sequence
	over $C_n$. A sequence $S_*$ obtained from $S$ by
	successively applying Lemma~\ref{lem:move} is called
	a \emph{terminal sequence} of $S$ if each replacement
	increases the length or preserves the length and increases
	the maximum multiplicity, and no further such replacement
	is possible.
\end{definition}

Since both the length and the maximum multiplicity are bounded above by $n$, this process terminates after finitely many steps. Thus every unsplittable minimal zero-sum sequence has a terminal sequence, which need not be unique.

By Lemma~\ref{lem:move}, $S_*$ is an unsplittable
minimal zero-sum sequence satisfying
$\supp(S_*)=\supp(S)$ and $|S_*|\geq |S|$.
 Choose an element $a\in\supp(S_*)$ of maximum
multiplicity and write
\begin{equation}\label{eq:reduction}
	\begin{aligned}
		&S_*=a^hT,\qquad a\notin\supp(T),\\
		&h=\mathsf{h}(S_*),\qquad q=\mathsf{h}(T),\\
		&D=\ord(a),\qquad
		K=\left\lfloor\frac{n}{h+1}\right\rfloor.
	\end{aligned}
\end{equation}

By construction and the minimality of $S_*$, we have
$|S_*|=h+|T|\geq |S|$ and $1\leq q\leq h<D$.

We shall use the notation in~\eqref{eq:reduction}
throughout the remainder of this section and in
Section~\ref{sec:pair}.
Note that $q$ denotes the maximum multiplicity of $T$
here, whereas in Theorem~\ref{thm:main} it denotes
the multiplicity of $b$ in $S$.

For any $b\in C_n$, we write
$b+[0,h]a=\{b,b+a,\ldots,b+ha\}$
for the arithmetic progression of length $h+1$
with initial term $b$ and common difference $a$.

\begin{lemma}\label{lem:progressions}
    For every $b\in C_n$, the arithmetic progression
    $b+[0,h]a$ contains at most $q+K-1$ terms of $T$,
    counted with multiplicity. Therefore, each coset of $\langle a\rangle$
    contains at most $\left\lfloor\frac{(q+K-1)D}{h+1}\right\rfloor$
    terms of $T$. More generally, if every arithmetic progression of
    the form $b+[0,h]a$ in a fixed coset contains at most
    $B_0$ terms of $T$, then that coset contains at most
    $\lfloor DB_0/(h+1)\rfloor$ terms of $T$.
\end{lemma}

\begin{proof}
If the progression does not meet $\supp(T)$, the first assertion
is immediate. Otherwise, let $j$ be the largest integer in $[0,h]$
such that $x=b+ja\in\supp(T)$. By Lemma~\ref{lem:exchange}\partno{exchange:i},
there is an $a$-sum $U\mid T$ through $x$ of length at most $K$.
For $0\le i<j$ we have $b+ia=x-(j-i)a$ with $1\le j-i\le h$.
Thus Lemma~\ref{lem:exchange}\partno{exchange:ii} gives
$\mathsf{v}_{b+ia}(U)=\mathsf{v}_{b+ia}(T)$ whenever $b+ia\in\supp(T)$.
    Since $x\mid U$, it follows that
    \[
    \begin{aligned}
        \sum_{i=0}^{h}\mathsf{v}_{b+ia}(T)
        &=\sum_{i=0}^{j-1}\mathsf{v}_{b+ia}(T)
        +\mathsf{v}_x(T)
        \leq |U|-1+q
        \leq q+K-1.
    \end{aligned}
    \]

    Now suppose that a fixed coset of $\langle a\rangle$
    contains $N$ terms of $T$.
    Consider all arithmetic progressions of the form
    $b+[0,h]a$, where $b$ ranges over this coset.
    Since $h+1\leq D$, each term of $T$ in the coset
    is counted exactly $h+1$ times.
If each progression contains at most $B_0$ terms, counting over
the $D$ starting points gives $(h+1)N\le DB_0$. Thus $N\leq\lfloor DB_0/(h+1)\rfloor$, where take
$B_0=q+K-1$.
\end{proof}

\section{Sequences with three distinct terms}\label{sec:three}

In this section, we characterize unsplittable minimal
zero-sum sequences with exactly three distinct terms.
We first establish an auxiliary result on subgroups
of $\mathbb Z^3$, which will be used in the proof
of Proposition~\ref{prop:three} and then give a complete characterization
of such sequences without imposing any restriction
on their lengths.
Finally, since $|S|>\lfloor n/4\rfloor+4$,
we derive further restrictions on the parameters,
thereby establishing case~\family{B} of
Theorem~\ref{thm:main}.

\begin{lemma}\label{lem:three-lattice}
    Let $H,q,r,p,t,u\in \mathbb N$  with
    $1\le p\le q$, $1\le t\le r$ and $1\le u\le H$. Let $ v=H+1-u$, $Q=q+1-p$, and $ R=r+1-t$.
    Let $\Lambda$ be the subgroup of $\mathbb Z^3$ generated by
    $ \lambda_a=(-1,p,t)$,
    $\lambda_b=(u,-1,R)$, and
    $\lambda_c=(v,Q,-1)$.
  Then the following statements hold.
    \begin{enumerate}
        \item\label{three-lattice:i} We have
            $\Lambda\cap\bigl([0,H]\times[0,q]\times[0,r]\bigr)
            =\{(0,0,0),(H,q,r)\}$.
       
        \item\label{three-lattice:ii} Every coset of $\Lambda$ in $\mathbb Z^3$ has a representative
        in $[0,H]\times[0,q]\times[0,r]$ different from $(H,q,r)$.
    \end{enumerate}
\end{lemma}

\begin{proof}
   
   \partno{three-lattice:i}
   Since $\lambda_a+\lambda_b+\lambda_c=(H,q,r)$,
   both $(0,0,0)$ and $(H,q,r)$ belong to $\Lambda$.
   Suppose that
   $(x,y,z)=i\lambda_a+j\lambda_b+k\lambda_c
   \in[0,H]\times[0,q]\times[0,r]$
   for some $i,j,k\in\mathbb Z$.
   
   If exactly one coefficient is positive, then the
   corresponding coordinate is negative.
   If exactly two coefficients are positive, then the
   same argument applies to $(H-x,q-y,r-z)$,
   whose coefficients are $1-i,1-j,1-k$.
   
   Thus the coefficients are either all nonpositive
   or all positive.
   Each generator has positive coordinate sum.
   In the first case, $x+y+z\geq0$ forces $i=j=k=0$.
   In the second case, $x+y+z\leq H+q+r$ forces
   $i=j=k=1$.
   This proves~\partno{three-lattice:i}.

    \smallskip
    \noindent\partno{three-lattice:ii} The determinant of the three rows is
    \[
    \begin{vmatrix}
        -1&p&t\\
        u&-1&R\\
        v&Q&-1
    \end{vmatrix}
    =(p+tQ)u+(t+pR)v+RQ-1>0.
    \]
    Hence every integer vector is a real linear combination of the
    three rows. Subtracting the integer parts of its coefficients
    gives a representative of the same coset of the form
    \[
    (x,y,z)=\alpha\lambda_a+\beta\lambda_b+\gamma\lambda_c,
    \qquad 0\le\alpha,\beta,\gamma<1.
    \]
    Since $-1<x=-\alpha+u\beta+v\gamma<u+v=H+1$ and $x$ is an
    integer, we have $0\le x\le H$. Similarly, $0\le y\le q$
    and $0\le z\le r$. By linear independence, $(H,q,r)$ has
    coefficients $(1,1,1)$ and is therefore excluded.
\end{proof}

\begin{proposition}\label{prop:three}
    Let $S=a^Hb^qc^r$ be a sequence over $C_n$, where $a,b,c$
    are pairwise distinct and $H\ge q\ge r\ge1$.
    Then $S$ is an unsplittable minimal zero-sum sequence if and only if
    $\sigma(S)=0$, $\langle b,c\rangle=C_n$ and
    \eqref{eq:Brel}\textendash{}\eqref{eq:Border} hold for some integers
    $1\le p\le q$, $1\le t\le r$ and $1\le u\le H$.
\end{proposition}

\begin{proof}
    \emph{Necessity.}
    Suppose that $S$ is an unsplittable minimal zero-sum
    sequence. Clearly, $\sigma(S)=0$.
    By Lemma~\ref{lem:delete}, we have
    $\Sigma(Sx^{-1})=C_n\setminus\{0\}$, for every $x\in\{a,b,c\}$.
    In particular, $\langle a,b,c\rangle=C_n$.

    Since $a-b\neq0$, some $V\mid Sb^{-1}$ has sum $a-b$.
    Thus $bV$ is a subsequence of $S$ with sum $a$,
    as in Chen~\cite[Lemma~2]{Chen22}.
    By minimality, $a\nmid bV$, since otherwise deleting
    one occurrence of $a$ from $bV$ would yield a
    nonempty proper zero-sum subsequence of $S$.
    If $bV$ consisted entirely of copies of $b$, then
    $a=pb$ for some $2\leq p\leq q<\ord(b)$,
    contrary to Lemma~\ref{lem:short}.
    Hence $bV$ contains both $b$ and $c$.
    Applying the same argument to the other two elements,
    we obtain $a=pb+tc$, $b=ua+Rc$, and
    $c=va+Qb$,
    where $1\leq p,Q\leq q$, $1\leq t,R\leq r$
    and $1\leq u,v\leq H$.
    Since $a=pb+tc$, it follows that
    $\langle b,c\rangle=C_n$.

    We claim that$u+v=H+1$, $p+Q=q+1$, and $t+R=r+1$.
    Indeed, if $u+v\leq H$, then adding the last two
    relations gives
    $(u+v)a+(Q-1)b+(R-1)c=0$, which yields a nonempty proper zero-sum subsequence
    of $S$, a contradiction.
    Hence $u+v\geq H+1$.
    Similarly, $p+Q\geq q+1$ and $t+R\geq r+1$.  Adding the three relations and subtracting
    $\sigma(S)=0$, we obtain
    \[
    (u+v-H-1)a+(p+Q-q-1)b+(t+R-r-1)c=0.
    \]
    Each coefficient is nonnegative and strictly smaller
    than the corresponding multiplicity in $S$.
    By minimality, all three coefficients must vanish.
    Therefore,
   $v=H+1-u$, $Q=q+1-p$, and $R=r+1-t$,
    which gives~\eqref{eq:Brel}.

    Let $\Lambda$ be as in Lemma~\ref{lem:three-lattice}.
    Define a homomorphism $\varphi$ from $\mathbb{Z}^3$
    to $C_n$ by
    $ \varphi(x,y,z)=xa+yb+zc$. Since $\langle b,c\rangle=C_n$, $\varphi$ is surjective. The three relations above imply that
    $\Lambda\subseteq\ker\varphi$. Suppose that $\Lambda\subsetneq\ker\varphi$.
    By Lemma~\ref{lem:three-lattice}\partno{three-lattice:ii}, a nonzero coset of
    $\ker\varphi/\Lambda$ has a representative
    $(x,y,z)\in[0,H]\times[0,q]\times[0,r]$.
    Since both $(0,0,0)$ and $(H,q,r)$ belong to
    $\Lambda$, we have
    $(x,y,z)\notin\{(0,0,0),(H,q,r)\}$.
    Moreover, $\varphi(x,y,z)=0$.
    Thus $a^xb^yc^z$ is a nonempty proper zero-sum
    subsequence of $S$, contradicting minimality.
    Therefore, $\ker\varphi=\Lambda$.

    By Lemma~\ref{lem:index} and the determinant computation
    in Lemma~\ref{lem:three-lattice}, we obtain
    \[
    \begin{aligned}
        n
        &=[\mathbb{Z}^3:\ker\varphi]\\
        &=[\mathbb{Z}^3:\Lambda]\\
        &=(p+tQ)u+(t+pR)v+RQ-1\\
        &=(pH+q)(r+1-t)+tH+(tq-pr)u+r,
    \end{aligned}
    \]
    which gives~\eqref{eq:Border}.

    \medskip
    \noindent
    \emph{Sufficiency.}
    Conversely, suppose that $\sigma(S)=0$,
    $\langle b,c\rangle=C_n$ and~\eqref{eq:Brel}\textendash{}\eqref{eq:Border} hold.
    Since
    $v=H+1-u$, $Q=q+1-p$, and $R=r+1-t$.
    By~\eqref{eq:Brel}, we have
    $-a+pb+tc=0$ and $ua-b+Rc=0$.
    Subtracting these two relations from
    $Ha+qb+rc=0$ gives $va+Qb-c=0$.
    Let $\Lambda$ and $\varphi$ be as above.
    Then $\Lambda\subseteq\ker\varphi$.
    Since $\langle b,c\rangle=C_n$, $\varphi$ is
    surjective. By Lemma~\ref{lem:index} and~\eqref{eq:Border}, obtain $[\mathbb{Z}^3:\ker\varphi]
    =n=[\mathbb{Z}^3:\Lambda]$.
    Hence $\ker\varphi=\Lambda$.
    It follows from Lemma~\ref{lem:three-lattice}\partno{three-lattice:i} that
    \[
    \ker\varphi\cap
    \bigl([0,H]\times[0,q]\times[0,r]\bigr)
    =\{(0,0,0),(H,q,r)\}.
    \]
    Therefore, $S$ is a minimal zero-sum sequence.

    It remains to prove that $S$ is unsplittable.
    By Lemma~\ref{lem:delete}, it suffices to show that $\Sigma(Sx^{-1})=C_n\setminus\{0\}$, for every $x\in\{a,b,c\}$.
    We first consider the deletion of one occurrence
    of $a$. Let $g\in C_n\setminus\{0\}$.
    By Lemma~\ref{lem:three-lattice}\partno{three-lattice:ii}, there exists $(x,y,z)\in[0,H]\times[0,q]\times[0,r]$
    such that $g=xa+yb+zc$. Since $g\neq0$, we have
    $(x,y,z)\neq(H,q,r)$.

    If $x<H$, then $g\in\Sigma(Sa^{-1})$.
    Suppose that $x=H$.
    Then $(y,z)\neq(q,r)$.
    It suffices to apply any one of the following applicable changes.

    If $x=H$, then $(y,z)\neq(q,r)$.
    Using the relations $a=pb+tc$, $b=ua+Rc$ and
    $c=va+Qb$, we obtain
    \[
    g=
    \begin{cases}
    	(H-1)a+(y+p)b+(z+t)c,
    	& \text{if } y<Q \text{ and } z<R,\\
    	(H-u)a+(y+1)b+(z-R)c,
    	& \text{if } y<q \text{ and } z\geq R,\\
    	(H-v)a+(y-Q)b+(z+1)c,
    	& \text{if } y\geq Q \text{ and } z<r.
    \end{cases}
    \]
    These cases cover all $(y,z)\neq(q,r)$.
    In each case, the coefficients of $a$, $b$ and $c$
    belong to $[0,H-1]$, $[0,q]$ and $[0,r]$,
    respectively.
    Hence $g\in\Sigma(Sa^{-1})$. Since $S$ is a minimal zero-sum sequence,
    we have $0\notin\Sigma(Sa^{-1})$.
    Consequently, $\Sigma(Sa^{-1})=C_n\setminus\{0\}$.
    By symmetry, the same conclusion holds for $b$ and $c$.
    Hence $S$ is unsplittable by Lemma~\ref{lem:delete}.
    \end{proof}

   We now derive further restrictions on the parameters
   in Proposition~\ref{prop:three} under $|S|>\lfloor n/4\rfloor+4$.

\begin{lemma}\label{lem:Bbound}
    Let $S=a^Hb^qc^r$ be an unsplittable minimal zero-sum sequence
    with parameters as in Proposition~\ref{prop:three}. Then $n\ge (r+1)(H+q)$.
  If $|S|>\lfloor n/4\rfloor+4$, then $r\le2$ and $pr\le4$.
\end{lemma}

\begin{proof}
    By~\eqref{eq:Border}, the expression $n-(r+1)(H+q)$ is affine
    in $u$. At $u=1$ and $u=H$, its values are, respectively,
    \[
    \begin{aligned}
        &(p-1)\bigl((r+1-t)H-r\bigr)
        \ge (p-1)(H-r),\\
        &(q-r)(H-1)+(t-1)\bigl((q-p)H+H-q\bigr)
        \ge (q-r)(H-1).
    \end{aligned}
    \]
    Since $1\le u\le H$, it follows that
    \[
    n-(r+1)(H+q)
    \ge \min\{(p-1)(H-r),(q-r)(H-1)\}\ge0.
    \]

    Suppose since $|S|>\lfloor n/4\rfloor+4$, then obtain $4|S|-n\ge17$. If $r\ge3$, then
    $H+q\ge2r\ge6$, and hence
    \[
    4|S|-n\le 4r-(r-3)(H+q)
    =12-(r-3)(H+q-4)\le12,
    \]
    a contradiction. Thus $r\le2$.

    If $r=1$ and $p\ge5$, then $q\ge p\ge5$, so the preceding
    lower bound gives $n-2(H+q)\ge4(H-1)$. Therefore,
    \[
    4|S|-n\le 2(H+q)+4-4(H-1)=8-2(H-q)\le8.
    \]
    If $r=2$ and $p\ge3$, then $H\ge q\ge p\ge3$. In this case,
    \[
    \begin{aligned}
        (p-1)(H-2)&\ge 2(H-2)\ge H+q-4,\\
        (q-2)(H-1)&=H+q-4+(q-3)(H-2)\ge H+q-4.
    \end{aligned}
    \]
    Thus $n-3(H+q)\ge H+q-4$, which gives $4|S|-n\le12$.
    Both cases contradict the length hypothesis. Hence $pr\le4$.
\end{proof}

Combining Proposition~\ref{prop:three} and
Lemma~\ref{lem:Bbound}, we obtain part~\family{B}
of Theorem~\ref{thm:main}.

\section{Restrictions on pairs of terms and arithmetic progressions}
\label{sec:pair}

In this section, we investigate the structure of
$\supp(T)$ when $|\supp(S)|\geq4$.
We first establish a restriction on the sums and
differences of pairs of elements in $\supp(T)$.
We then use this restriction to show that, with at
most one exception, all elements of $\supp(T)$ lie
in an arithmetic progression with common difference $a$.

\begin{proposition}\label{prop:pair}
	Let $S$ be an unsplittable minimal zero-sum sequence
	over $C_n$ satisfying $|S|>\lfloor n/4\rfloor+4$
	with $|\supp(S)|\geq4$, and use the notation
	of~\eqref{eq:reduction}.
	For all $x,y\in\supp(T)$ with $x-y\notin[-h,h]a$,
	then $x+y\in[1,h]a$.
\end{proposition}

The proof of Proposition~\ref{prop:pair} is divided
into several steps.
The only computer-assisted verification is given
in Section~\ref{sec:finite}.

\subsection{Partition bounds and disjoint translates}
\label{sec:partition}
For the function $f$ defined in Section~\ref{sec:subsum-lemmas},
the table in Lemma~\ref{lem:squarefree} and the inequality
$k^2/6>4k$ for $k\ge29$ give
\begin{equation}\label{eq:f}
    \begin{aligned}
        f(k)&\ge4k-8  &&(k\ge0),\\
        f(k)&\ge6k-19 &&(0\le k\le10),\\
        f(k)&\ge4k-1  &&(k\ge9).
    \end{aligned}
\end{equation}
We also have $f(k)\ge4k$ for $k\ge10$.

For integers $s\ge0$ and $k\ge1$, write $s=ik+j$ with $0\le j<k$
and define
\[
F(s,k)=(k-j)f(i)+jf(i+1).
\]

To extend the bounds in Lemma~\ref{lem:squarefree}
to sequences with repeated terms, we partition a
sequence into squarefree subsequences whose lengths
differ by at most one.
\begin{lemma}\label{lem:layers}
    Let $V$ be a nonempty sequence over $G=C_n$ of length $s$ with
    $\mathsf{h}(V)\le k$. For fixed $k$, the function $F(s,k)$ is
    nondecreasing in $s$. Moreover, the following assertions hold.
    \begin{enumerate}
        \item\label{layers:i} If $V$ is zero-sum-free, then $|\Sigma(V)|\ge F(s,k)$.
        \item\label{layers:ii} If $V$ is minimal zero-sum and $s,k\ge2$, then $n\ge F(s,k)$.
    \end{enumerate}
\end{lemma}

\begin{proof}
    List equal terms consecutively and distribute the terms cyclically
    among $k$ subsequences $V_1,\ldots,V_k$. Then $V=V_1\cdots V_k$ and
    \[
    |V_r|=\begin{cases}
        i+1 & (1\le r\le j),\\
        i   & (j<r\le k).
    \end{cases}
    \]
    Since no term occurs more than $k$ times, each $V_r$ is squarefree.
    In \partno{layers:i} every $V_r$ is zero-sum-free. In \partno{layers:ii}
    at least two factors are nonempty, so each nonempty factor is a
    proper subsequence of $V$ and hence zero-sum-free.
    By Lemmas~\ref{lem:squarefree} and~\ref{lem:blocks}, applied to
    the nonempty factors, and the convention $f(0)=0$, we obtain
    \[
    F(s,k)=\sum_{r=1}^k f(|V_r|)
    \le \sum_{r=1}^k |\Sigma(V_r)|
    \le \begin{cases}
        |\Sigma(V)| & \text{in \partno{layers:i}},\\
        n & \text{in \partno{layers:ii}}.
    \end{cases}
    \]
    Finally, $F(s+1,k)-F(s,k)=f(i+1)-f(i)\ge0$.
\end{proof}

Applying~\eqref{eq:f} to the nonempty layers gives
\begin{equation}\label{eq:F-bounds}
    \begin{aligned}
        F(s,k)&\ge4s-8k  &&(s\ge0),\\
        F(s,k)&\ge6s-19k &&(0\le s\le10k),\\
        F(s,k)&\ge4s-k   &&(s\ge9k).
    \end{aligned}
\end{equation}

We next establish the disjointness of certain
arithmetic progressions and derive bounds on the
multiplicities of the terms in $S_*$.

\begin{lemma}\label{lem:multiplicity}
	Under the hypotheses of Proposition~\ref{prop:pair},
	for each fixed $x\in\supp(T)$, the arithmetic progression $jx+[0,h]a$, where $0\leq j\leq
	\left\lfloor\frac{\mathsf{v}_x(T)}{2}\right\rfloor$, are pairwise disjoint.
	Moreover, with $t=\lfloor q/2\rfloor$, we have
	\begin{equation}\label{eq:rect}
		\begin{aligned}
			&h\geq3,\qquad q\leq\min\{2K-1,23\},\qquad
			(t-3)(h-19)\leq48,\\
			&n\geq(h+1)(t+1)-1+F(|T|-t,q).
		\end{aligned}
	\end{equation}
\end{lemma}

\begin{proof}
	Since $|S_*|\geq|S|$, we have $4|S_*|-n\geq17$.
	If $h=1$, deleting one term leaves a squarefree
	zero-sum-free sequence.
	Lemma~\ref{lem:squarefree} and~\eqref{eq:f} give
	$n-1\geq4(|S_*|-1)-8$, a contradiction.
	For $h\geq2$, Lemma~\ref{lem:layers}\partno{layers:ii}
	and~\eqref{eq:F-bounds} give
	$n\geq F(|S_*|,h)\geq4|S_*|-8h$.
	Thus $8h\geq17$ and $h\geq3$.
	
	Fix $x\in\supp(T)$.
	Suppose that two of the above arithmetic progressions
	intersect.
	Then $vx=ua$ for some integers
	$1\leq v\leq\lfloor\mathsf{v}_x(T)/2\rfloor$
	and $|u|\leq h$.
	If $u\leq0$, then $a^{-u}x^v$ is a nonempty proper
	zero-sum subsequence of $S_*$, a contradiction.
	If $u\geq v$, Lemma~\ref{lem:move} allows us to
	replace $v$ copies of $x$ by $u$ copies of $a$,
	increasing the length or, when $u=v$, the maximum
	multiplicity.
	If $0<u<v$, then
	$h\geq\mathsf{v}_x(T)\geq2v>2u$,
	so the reverse replacement increases the length.
	Both replacements contradict the choice of $S_*$.
	
	Choose $x\in\supp(T)$ with $\mathsf{v}_x(T)=q$.
	The $t+1$ pairwise disjoint arithmetic progressions
	$jx+[0,h]a$, $0\leq j\leq t$, form $\Sig(a^hx^t)$.
	Thus $t+1\leq K$, so $q\leq2t+1\leq2K-1$.
	Since $a^hx^t$ is a proper subsequence of $S_*$,
	we have $|\Sigma(a^hx^t)|=(h+1)(t+1)-1$.
	Indeed, for $t\geq1$, disjointness gives the hypothesis
	of Lemma~\ref{lem:rectangle}, and for $t=0$,
	this follows from $h<D$.
	
	Applying Lemma~\ref{lem:blocks}\partno{blocks:ii} to
	$S_*=(a^hx^t)(Tx^{-t})$ and
	Lemma~\ref{lem:layers}\partno{layers:i} to $Tx^{-t}$
	yields
	\[
	n\geq(h+1)(t+1)-1+F(|T|-t,q).
	\]
	Using~\eqref{eq:F-bounds} and
	$n\leq4(h+|T|)-17$, we obtain
	$(t-3)h\leq3t+8q-17$.
	Substituting $q\leq2t+1$ and $q\leq h$,
	respectively, gives $(t-3)(h-19)\leq48$, $
	(t-11)(h-3)\leq16$.	If $q\geq24$, then $t\geq12$ and $h\geq24$,
	so the second product is at least $21$,
	a contradiction.
	Hence $q\leq23$.
\end{proof}

\subsection{Four pairwise disjoint arithmetic progressions}\label{sec:large}

\noindent
\textbf{Proof of Proposition~\ref{prop:pair}.}
Suppose, to the contrary, that there exist
$b,c\in\supp(T)$ such that $b-c\notin[-h,h]a$, and
$b+c\notin[1,h]a$.
Neither $b$ nor $c$ need have multiplicity $q$.
Throughout the proof we retain $q=\mathsf{h}(T)$ and
$t=\lfloor q/2\rfloor$. Set $X=\{0,b,c,b+c\}$, and $R=T(bc)^{-1}$.

By minimality and Lemma~\ref{lem:short},
$\supp(T)\cap[-h,h+1]a=\varnothing$. Indeed, minimality
excludes $[-h,0]a$, and $a\notin\supp(T)$. The remaining
multiples are excluded by Lemma~\ref{lem:short}, with
$(h+1)a=0$ if $h+1=D$.
Also $b+c\notin[-h,0]a$, since otherwise $a^jbc$ would be
a nonempty proper zero-sum subsequence of $S_*$ for some
$j\in[0,h]$, as $|\supp(T)|\ge3$. Thus none of
$b,c,b-c,b+c$ belongs to $[-h,h]a$.

The difference of any two distinct elements of $X$ is, up to
sign, one of these four elements. Hence the four progressions $x+[0,h]a$, for any $x\in X$,
are pairwise disjoint. Each contains $h+1$ elements, and each
of the $n/D$ cosets of $\langle a\rangle$ contains at most
$\lfloor D/(h+1)\rfloor$ of them. Their union is $\Sig(a^hbc)$.
Since $R$ is nonempty, $a^hbc$ is zero-sum-free and
$|\Sigma(a^hbc)|=4(h+1)-1$.
Applying Lemma~\ref{lem:blocks}\partno{blocks:ii} to $S_*=(a^hbc)R$
and Lemma~\ref{lem:layers}\partno{layers:i} to $R$, we obtain
\[
4h+3+F(|T|-2,q)\le n\le4(h+|T|)-17.
\]
Therefore,
\begin{equation}\label{eq:four}
    \begin{aligned}
        &4(h+1)\le n,\qquad
        \frac nD\left\lfloor\frac D{h+1}\right\rfloor\ge4,\\
        &F(|T|-2,q)\le n-4h-3\le4(|T|-2)-12.
    \end{aligned}
\end{equation}
For the rest of this section set $B=n/4$ and $\delta=B-h$.
In the arguments on circles in Sections~\ref{sec:full-order}
and~\ref{sec:half-order}, intervals of real coordinates have
their usual real meaning, even when the endpoints are integers.
By~\eqref{eq:four} and $4|S_*|-n\ge17$,
\begin{equation}\label{eq:excess}
    \delta\ge1,\qquad
    |T|-\delta=|S_*|-\frac n4\ge\frac{17}{4},
    \qquad |T|\ge6.
\end{equation}

We now consider the case $n\geq800$.
Under the above assumption, we derive further
restrictions on the multiplicities of the terms
in $S_*$ and on the order of $a$, thereby reducing
the proof of Proposition~\ref{prop:pair} to three cases
for such group orders.

\begin{lemma}\label{lem:large-orders}
    Under the counterexample assumption of Section~\ref{sec:large}, if $n\ge800$, then $q\le7$, $K=4$,
    and one of the following holds.
    \begin{enumerate}
        \item\label{large-orders:i} $D=n$, $|T|\le24$, and $9h>2n$.
        \item\label{large-orders:ii} $D\in\{n/2,n/4\}$, $|T|\le28$, and $14h>3n$.
    \end{enumerate}
\end{lemma}

\begin{proof}
    Suppose first that $q\ge8$. If $|T|-2\ge10q$, then every layer
    in $F(|T|-2,q)$ has size at least ten. Since $f(i)\ge4i$ for
    $i\ge10$, this contradicts~\eqref{eq:four}. Thus $|T|-2<10q$.
    As $t\ge4$, we also have $|T|-t<10q$. It follows from
    \eqref{eq:F-bounds} and~\eqref{eq:rect} that
    \[
    (h+1)(t+1)-1+6(|T|-t)-19q\le n\le4|S_*|-17.
    \]
    Substituting $|T|=|S_*|-h$ gives
    $2|S_*|\le(5-t)h+5t+19q-17$.
    By~\eqref{eq:rect}, $q\le23$, so $4\le t\le11$.
    If $t=4$, then $q\le9$ and $(t-3)(h-19)\le48$ gives
    $h\le67$. Hence $2|S_*|\le241$.
    If $5\le t\le11$, then $h\ge q$ and $q\le2t+1$ give
    \[
    2|S_*|\le(24-t)(2t+1)+5t-17
    =345-2(t-13)^2\le337.
    \]
    Both cases contradict $|S_*|\ge\lfloor n/4\rfloor+5\ge205$.
    Hence $q\le7$.

    If $|T|-2\ge9q$, then~\eqref{eq:F-bounds} gives
    $F(|T|-2,q)\ge4(|T|-2)-q$, contradicting~\eqref{eq:four}.
    Thus $|T|-2<9q$ and $|T|\le64$. Since $B\ge200$,
    \eqref{eq:excess} gives
    \[
    \frac n{h+1}=\frac{4B}{B-\delta+1}
    \le\frac{4B}{B-64+17/4+1}<5.7.
    \]
    Therefore $K\le5$ and $n/D\le5$ since $D\ge h+1$.
    If $n/D=3$, then $D/(h+1)<1.9$, contrary to~\eqref{eq:four}.
    Thus $n/D\in\{1,2,4,5\}$.

    By Lemma~\ref{lem:progressions}, each progression $x+[0,h]a$
    contains at most $q+K-1\le11$ terms of $T$, counted with
    multiplicity. In $\langle a\rangle$ the only possible positions
    are in $[h+2,D-h-1]a$, which has $\max\{0,D-2(h+1)\}$ elements.
    For $D=n$ at most four progressions suffice to cover this interval.
    For $D=n/2$ one suffices, and for $D=n/4$ or $n/5$ the interval
    is empty. Each other coset contributes at most
    $\lfloor11D/(h+1)\rfloor$ terms by Lemma~\ref{lem:progressions}.
    
    Since $n/(h+1)<5.7$, the upper bounds for $|T|$
    are $44,42,45$ and $48$ for $D=n,n/2,n/4$ and $n/5$,
    respectively. Thus $|T|\leq48$.
    By~\eqref{eq:excess},
    \[
    \frac{n}{h+1}\leq\frac{4B}{B-48+17/4+1}<5.1.
    \]
    Repeating the same argument gives $|T|\leq44$,
    and hence
    \[
    \frac{n}{h+1}\leq\frac{4B}{B-44+17/4+1}<5.
    \]
    Together with~\eqref{eq:four}, this yields
    $K=4$ and $n/D\in\{1,2,4\}$.

    Each progression $x+[0,h]a$ now contains at most ten terms of
    $T$. We claim that any interval of at most $h+1$ consecutive
    positions in such a progression contains at most four terms of
    $T$ if every two occurrences in the interval have sum in $[-h,h]a$.
    Assume that the interval meets $\supp(T)$ and let $y$ be its last
    occupied value. If $\mathsf{v}_y(T)\geq4$, then
    Lemma~\ref{lem:multiplicity} implies
    $2y\notin[-h,h]a$, a contradiction. Thus $y$ occurs at
    most three times. By Lemma~\ref{lem:exchange}\partno{exchange:ii}, an
    $a$-sum through $y$ contains all earlier occurrences in the
    interval. Two such occurrences would form a proper subsequence
    of this $a$-sum with sum in $[-h,h]a$, contrary to
    Lemma~\ref{lem:exchange}\partno{exchange:i}. This proves the claim.

    \smallskip
    \noindent\textbf{Case 1.}$D=n$.
    Remove the first and last $h+1$ positions of $[h+2,D-h-1]a$.
    The remaining coefficients lie in $[2h+3,D-2h-2]$, an interval
    of fewer than $h+1$ positions since $D<5(h+1)$.
    For any two such coefficients $i,j$ we have
    \[
    -h\le4h+6-D\le i+j-D\le D-4h-4\le h.
    \]
    The claim bounds the middle interval by four terms. Hence
    $|T|\le10+4+10=24$.

    \smallskip
    \noindent\textbf{Case 2.}$D=n/2$.
    Since $2D<5(h+1)$, the interval $[h+2,D-h-1]$ has fewer than
    $(h+1)/2$ positions. For any two coefficients $i,j$ in it,
    \[
    -h\le2h+4-D\le i+j-D\le D-2h-2\le h.
    \]
    By the claim and Lemma~\ref{lem:progressions} for the other coset, $|T|\le4+\left\lfloor\frac{5n}{h+1}\right\rfloor\le28 $.

    \smallskip
    \noindent\textbf{Case 3.}$D=n/4$.
    Here $D<5(h+1)/4$, so $[-h,h]a=\langle a\rangle$ and no term
    of $T$ lies in $\langle a\rangle$. In the coset of order two
    in $G/\langle a\rangle$, every pair of terms sums into
    $\langle a\rangle$. The claim bounds each progression in this
    coset by four terms. Applying Lemma~\ref{lem:progressions} with
    bounds $4,10,10$ in the three nonzero cosets gives
    \[
    |T|\le\left\lfloor\frac{4D}{h+1}\right\rfloor
    +2\left\lfloor\frac{10D}{h+1}\right\rfloor
    \le4+2\cdot12=28.
    \]

    Finally, $\delta\le |T|-17/4$ by~\eqref{eq:excess}, and $B\ge200$.
    For $D=n$ we have $9\delta\le9(24-17/4)=711/4<B$,
    which gives $9h>2n$. For $D=n/2$ or $n/4$ we have
    $7\delta\le7(28-17/4)=665/4<B$, which gives $14h>3n$.
\end{proof}

By Lemma~\ref{lem:large-orders}, to prove
Proposition~\ref{prop:pair} for $n\geq800$,
it suffices to exclude the following three cases:
	(i) $D=n$ and $h>8\delta$.
 (ii)$D=n/2$ and $h>6\delta$.
(iii) $D=n/4$ and $h>6\delta$. We shall exclude these three cases in
Sections~4.3--4.5, respectively, without imposing
any lower bound on $n$.

 We first
establish an auxiliary result on sequences of
ordered pairs over abelian groups of order four.
The following lemma will be used to exclude
the cases $D=n$ and $D=n/2$ arising in
Lemma~\ref{lem:large-orders}.

\begin{lemma}\label{lem:weight}
    Let $G'=C_4$ or $C_2\oplus C_2$, and let
    \[
    (g_i,c_i)_{i=1}^{m},\qquad
    (g_i,c_i)\in (G'\setminus\{0\})\times\mathbb R,
    \]
    be a sequence of ordered pairs with $m\ge6$.
    Suppose that the following conditions hold.
    \begin{enumerate}
        \item\label{weight:i} If $g_i=g_j$, then $c_i-c_j\in\mathbb Z$.
        For every nonempty $I\subseteq\{1,\ldots,m\}$ with
        $\sum_{i\in I}g_i=0$, we have $\sum_{i\in I}c_i\ge1$.
        \item\label{weight:ii} For every $g\in G'\setminus\{0\}$ and every real number $r<1$,
        \[
        \bigl|\{i\in\{1,\ldots,m\}:(g_i,c_i)=(g,r)\}\bigr|
        \leq\ord(g)-1.
        \]
        \item\label{weight:iii} For each $i$ there is a set $I\subseteq\{1,\ldots,m\}$
        containing $i$ such that $\sum_{j\in I}g_j=0$.
        Moreover, $g_i\notin\{g_j,-g_j\}$ for some distinct $i,j$.
    \end{enumerate}
    Then
    \[
    \sum_{i=1}^{m}(1-c_i)\le4.
    \]
\end{lemma}

\begin{proof}
    For each fixed first coordinate, arrange the numbers $1-c_i$
    in nonincreasing order. By \partno{weight:i}, if $I$ is nonempty and
    $\sum_{i\in I}g_i=0$, then
    \[
    \sum_{i\in I}(1-c_i)\le |I|-1.
    \]
    If the first coordinate has order two, the first two entries,
    when present, have sum at most one. They cannot both be positive,
    since by \partno{weight:i} and \partno{weight:ii} they would differ by at least
    one. Thus all entries after the first are nonpositive, and a list
    of length at least two has sum at most one.

    Suppose $G'=C_2\oplus C_2$. At least two distinct first coordinates
    occur by \partno{weight:iii}. If exactly two occur, each occurs at least
    twice, since a zero sum using only these two elements uses each
    an even number of times. If all three occur, their first entries
    sum to at most two, since the three nonzero elements sum to zero.
    In either case the total is at most two.

    Now let $G'=C_4$. By \partno{weight:iii}, $2$ and at least one odd
    element occur as first coordinates. Write $A_i,B_i,E_i$ for the
    entries corresponding to $1,3,2$, respectively. Interchanging
    $1$ and $3$ if necessary, assume that $A_1$ is the largest entry
    among the two odd classes. Whenever the entries exist, we have $A_1+B_1\le1$, $A_1+A_2+E_1\le2$,
    $A_1+A_2+A_3+A_4\le3$,
    and the same inequalities hold with $A$ and $B$ interchanged.

    \smallskip
   \noindent\textbf{Case 1.}$A_1\le1$.
    Within either odd class the positive entries are equal, since
    they lie in $(0,1]$ and differ by integers. By \partno{weight:ii}
    there are at most three in each class.
    Since $x=\max\{0,A_1\}$ and $y=\max\{0,B_1\}$, with $y=0$ if the
    $B$ list is empty. Then $0\le y\le x\le1$ and $x+y\le1$.
    If $E_2$ exists, the total is at most $3(x+y)+1\le4$.

    Suppose $E_1$ is the only entry in its class. If $A_2$ exists,
    use $A_1+A_2+E_1\le2$. The remaining entries contribute at most
    $x+3y\le2(x+y)\le2$. If $A_2$ is absent, then $B_2$ exists.
    Use $B_1+B_2+E_1\le2$. The remaining entries contribute at most
    $x+y\le1$.

    \smallskip
    \noindent\textbf{Case 2.}$A_1>1$.
    Every $B$ entry is negative. If $A_2$ is absent, then $B_1$ must
    exist by \partno{weight:iii}, since a single $1$ together with any
    number of copies of $2$ cannot sum to zero in $C_4$.
    If $E_2$ exists, use $A_1+B_1\le1$ and the bound of one for
    the $E$ list. Otherwise $B_3$ exists, and
    $B_1+B_2+E_1\le2$ and $A_1+B_3\le1$ suffice.

    Suppose $A_2$ exists. Use $A_1+A_2+E_1\le2$. All remaining
    $B$ and $E$ entries are nonpositive. We may assume $A_3>0$,
    since otherwise we are done. If $A_4$ exists, a positive $A_6$
    would force $A_3\ge A_6+1$ by \partno{weight:i} and \partno{weight:ii}.
    This contradicts $A_1+A_2+A_3+A_4\le3$.
    Thus the entries from $A_5$ onward contribute at most $A_2$,
    and
    \[
    \sum_{i\ge3} A_i\le A_3+A_4+A_2\le3-A_1<2.
    \]
    If $A_4$ is absent and $B_1$ exists, use $A_3+B_1\le1$.
    Otherwise, with both $A_4$ and $B_1$ absent, $E_2$ exists and
    $A_3+E_2\le A_3+2-A_1-A_2\le2-A_1<1$.
    This proves the assertion.
\end{proof}

\paragraph{Application to \texorpdfstring{$T$}{T}.}
In Sections~\ref{sec:full-order} and~\ref{sec:half-order} we treat $D=n$ and $D=n/2$.
Whenever we apply Lemma~\ref{lem:weight}, we associate to each
occurrence $x$ in $T$ an ordered pair
$(g_x,c_x)\in(G'\setminus\{0\})\times\mathbb R$.
The second coordinate measures a signed deviation on a circle.
For each subsequence $U\mid T$, define
\[
(g_U,c_U)
=\sum_{x\mid U}(g_x,c_x)
=\left(\sum_{x\mid U}g_x,\sum_{x\mid U}c_x\right),
\]
where the sums count occurrences with multiplicity.

 The first
coordinate is added in $G'$ and the second in $\mathbb R$.
We do not assume that the assignment of $g_x$ to $x$ extends to a homomorphism
on $C_n$.

We record the common argument. In each application $c_T=\delta$,
equal first coordinates give second coordinates differing by
integers, and equal pairs represent equal elements of $C_n$.
For every nonempty $U\mid T$ with $g_U=0$, we will have $c_U\in\mathbb Z$, $|c_U|<h$, and $\sigma(U)=c_Ua$.

If $c_U\le0$, then $a^{-c_U}U$ is a nonempty proper zero-sum
subsequence of $S_*$. Hence $c_U\ge1$, giving (i).

For \partno{weight:ii}, suppose that $(g_x,c_x)$ occurs at least
$d=\ord(g_x)$ times and $c_x<1$. Taking $d$ of these
occurrences gives $dx=ja$ with $j=dc_x\in\mathbb Z$ and
$1\le j<d\le4$. Since $h>6\delta\ge6$, we have $h\ge2j$.
By Lemma~\ref{lem:move}, replacing $j$ copies of $a$ by $d$
copies of $x$ increases the length, a contradiction.

By Lemma~\ref{lem:exchange}, every occurrence lies in an $a$-sum.
We verify below that $g_U=0$ for every $a$-sum $U$ and exhibit
two terms $x,y$ with $g_x\notin\{g_y,-g_y\}$. This gives
\partno{weight:iii}. Since $|T|\ge6$ by~\eqref{eq:excess},
Lemma~\ref{lem:weight} then gives the contradiction
\[
\frac{17}{4}\le |T|-\delta
=|T|-c_T=\sum_{x\mid T}(1-c_x)\le4.
\]
\subsection{The case \texorpdfstring{$\ord(a)=n$}{ord(a)=n}}
\label{sec:full-order}

Suppose that $D=n$ and $h>8\delta$. Use coordinates in $\mathbb R/(4B\mathbb Z)$ with $a=1$.
The four points of $X$ have circular gaps at least $h+1$, as do the
points of $-X$. Write the latter in increasing order, starting at
$y_0=0$ and ending with the auxiliary endpoint $y_4=4B$.
For any subsum $z$ of $R$ (including zero), $z$ avoids the open arcs
$(y_i-h,y_i)$. Indeed, otherwise $z+x$ for some $x\in X$ can be
completed to zero with fewer than $h$ copies of $a$, contradicting minimality.
Thus $z\in[y_i,y_{i+1}-h]$ for some $i$ modulo the circle.
 The same bounds hold for the $i$th point of $X$, numbered
from zero in increasing order, by the spacing of the four points.
Indeed, $y_i\ge ih$ and $y_{i+1}-h\le4B-(4-i)h=ih+4\delta$.
Thus in either case we can write
\begin{equation}\label{eq:bands}
    z=iB+c_z,\qquad -i\delta\le c_z\le(4-i)\delta,\qquad i=0,1,2,3 .
\end{equation}
To each such point $z$ associate $(g_z,c_z)=(i\bmod 4,c_z)$
in $C_4\times\mathbb R$. The four intervals $[ih,ih+4\delta]$
are disjoint. The points of $X$ lie in distinct intervals.

If $z,z'$ and $z+z'$ all admit the representation~\eqref{eq:bands},
their ordered pairs satisfy
\[
(g_{z+z'},c_{z+z'})=(g_z+g_{z'},c_z+c_{z'}).
\]
Indeed, let $i,j,k$ be their respective indices and set
$s=k-i-j\in[-6,3]$. For some integer $t$,
\[
c_z+c_{z'}-c_{z+z'}=(s+4t)B
\in[(s-4)\delta,(s+8)\delta].
\]
As $B>9\delta$, the absolute value is less than $2B$.
For $+B$ we would need $s=1,-3$, giving an upper bound
$9\delta<B$. For $-B$ we would need $s=-5,-1,3$, giving a lower
bound $-9\delta>-B$. Thus the difference is zero and
$k\equiv i+j\pmod4$. This proves additivity for subsums of $R$
and for $b+c$.

For $U\mid T$, write $\sigma(U)$ as a subsum of $R$ plus a point
of $X$. By additivity on the two parts,
\[
\sigma(U)\equiv g_U B+c_U\pmod{4B},\qquad
-6\delta\le c_U\le8\delta,
\]
where we use any integer representative of $g_U$.
Since $\sigma(T)=-B+\delta$ and $B>9\delta$, we get
$(g_T,c_T)=(3,\delta)$. If $\sigma(U)=a$, then $g_U=0$,
since $|1-c_U|\le1+8\delta<B$. If $g_U=0$, then $c_U$ is
an integer with $|c_U|\le8\delta<h$ and $\sigma(U)=c_Ua$.

Each term $x$ of $T$ has $g_x\ne0$, since otherwise
$x\in[0,\lfloor4\delta\rfloor]a$, contrary to the exclusions preceding
\eqref{eq:four}. Equal first coordinates give second coordinates
differing by integers, and equal pairs determine the same element.
The four first coordinates $0,g_b,g_c,g_b+g_c$ are distinct, so
$g_b\notin\{g_c,-g_c\}$. Lemma~\ref{lem:weight} now gives the
contradiction described above.

\subsection{The case \texorpdfstring{$\ord(a)=n/2$}{ord(a)=n/2}}
\label{sec:half-order}

Suppose that $D=n/2$ and $h>6\delta$. Choose a generator $g_0$
with $a=2g_0$. Such a generator exists by lifting a unit modulo
$n/2$ to a unit modulo $n$. Represent $jg_0$ by $j/2$ on
$\mathbb R/(2B\mathbb Z)$, so $a$ has coordinate $1$.
The elements of $\langle a\rangle$ have integral coordinates.
We call terms in the other coset \emph{outer terms}.
Their coordinates are half-integral. We have $B>7\delta$.

\smallskip
\noindent\emph{\caseheading{}\label{case:inner} Some term of $T$ lies in $\langle a\rangle$.}
Fix such an occurrence $z_0$. Its coordinate lies in
$[B-\delta,B+\delta]$ by the exclusions preceding~\eqref{eq:four}.
For each subsum $z\in\langle a\rangle$ of $Tz_0^{-1}$,
both $z$ and $z+z_0$ avoid $(-h,0)$ by minimality.
Writing $-z_0=B+u$ on the circle, with $|u|\le\delta$, shows that
$z$ lies in $[0,\delta+u]$ or $[B+u,B+\delta]$. In particular,
\[
z=iB+c_z,\qquad i\in\{0,1\},\qquad
-i\delta\le c_z\le(2-i)\delta.
\]
For now associate the pair $(i\bmod 2,c_z)$ in $C_2\times\mathbb R$
to $z$. These pairs add whenever the two summands and their sum
have the displayed form. Indeed, the difference of the second
coordinates is a multiple of $B$ of absolute value at most
$6\delta<B$. Including $z_0$ separately with pair $(1,z_0-B)$,
we obtain for each $U\mid T$ with $\sigma(U)\in\langle a\rangle$
a pair $(\varepsilon_U,c_U)$ satisfying
\[
\sigma(U)\equiv\varepsilon_U B+c_U\pmod{2B},
\qquad |c_U|\le3\delta.
\]
These pairs are additive on disjoint subsequences with sums in
$\langle a\rangle$, by the construction with $z_0$ separated.
We have $(\varepsilon_T,c_T)=(1,\delta)$, and every individual
term in $\langle a\rangle$ has first coordinate $1$.

The number of outer terms is even since $\sigma(T)=-ha$, and
positive since $\supp(S_*)$ generates $G$ by Lemma~\ref{lem:delete}.
If there are exactly two, let $P$ be their product. For the terms
in $\langle a\rangle$, any two second coordinates sum to at least
one by minimality, and a second coordinate below one cannot repeat
by Lemma~\ref{lem:move}, as in the verification of Lemma~\ref{lem:weight}\partno{weight:ii}.
Thus, as in the order-two case of Lemma~\ref{lem:weight}, the sum
of $1-c_x$ over these terms is at most one, and all but the largest
entry are nonpositive. There are at least four such terms.
If $\varepsilon_P=0$, then $c_P\ge1$, so $2-c_P\le1$.
If $\varepsilon_P=1$, adjoin the term $x$ maximizing $1-c_x$ in
$\langle a\rangle$. Then $\varepsilon_{Px}=0$ and $3-c_{Px}\le2$.
In either case $|T|-\delta\le2$, contrary to~\eqref{eq:excess}.

Suppose there are at least four outer terms. For distinct outer
occurrences $x,y$, let $c_{xy}$ denote the second coordinate of
the pair associated to the subsequence $xy$. Thus
$-\delta\le c_{xy}\le2\delta$. For four distinct outer occurrences
additivity gives
\[
c_{xy}+c_{zt}=c_{xz}+c_{yt}=c_{xt}+c_{yz}.
\]
Hence we can set
\[
c_x=\frac{c_{xy}+c_{xz}-c_{yz}}2,\qquad c_x+c_y=c_{xy}.
\]
The first expression is independent of the auxiliary occurrences
$y,z$ by the preceding identities, changing one index at a time.
Since $2x=(x+y)+(x+z)-(y+z)$ on the circle, $x-c_x$ is a
multiple of $B/2$. Write $x-c_x=k_xB/2$ modulo $2B$ for every
term $x$ of $T$, with $k_x=2$ for terms in $\langle a\rangle$.
All outer terms have the same parity of $k_x$, since
$(x-c_x)+(y-c_y)$ is a multiple of $B$.

We now assign $(g_x,c_x)$ to each term. If all outer $k_x$ are
odd, take $G'=C_4$ and $g_x=k_x\bmod4$. Otherwise take
$G'=C_2\oplus C_2$ and since $g_x=(\pi(x),\,k_x/2\bmod2)$,
where $\pi$ is the natural projection of $G$ onto $G/\langle a\rangle\cong C_2$.
In either case $g_x\ne0$. Equal first coordinates give second
coordinates differing by integers, and equal pairs determine
the same element of $G$.

Pairing the outer terms of any $U$ with $\sigma(U)\in\langle a\rangle$
shows that the sum of the second coordinates equals $c_U$ as
defined above. Moreover, $g_U=0$ holds exactly when
$\sigma(U)\in\langle a\rangle$ and $\varepsilon_U=0$.
Thus $g_U=0$ implies $c_U\in\mathbb Z$, $|c_U|\le3\delta<h$
and $\sigma(U)=c_Ua$. Every $a$-sum has $g_U=0$ since $1+3\delta<B$.
An outer term and $z_0$ have first coordinates that are neither
equal nor opposite. This gives the contradiction by Lemma~\ref{lem:weight}.

\smallskip
\noindent\emph{\caseheading{} No term of $T$ lies in $\langle a\rangle$.}
For the original pair $b,c$, both $b+c$ and $c-b$ have coordinates
in $[B-\delta,B+\delta]$. Write $b+c=B+u$ and $c-b=B+v$ modulo
$2B$ with $|u|,|v|\le\delta$. Then $2b=u-v$ and $2c=u+v$ modulo
$2B$, so $b,c$ lie within $\delta$ of distinct multiples of $B$.

If a subsum $z$ of $R$ lies in $\langle a\rangle$, both $z$ and
$z+b+c$ avoid $(-h,0)$. Otherwise both $z+b$ and $z+c$ avoid
this interval. Applying the interval calculation in Case~\ref{case:inner} with
shifts $b+c$ and $c-b$, respectively, we obtain
\[
z=iB+c_z,\qquad i\in\{0,1\},\qquad
c_z\in\begin{cases}
    [-\delta,2\delta] &\text{if }z\in\langle a\rangle,\\
    [-2\delta,3\delta] &\text{otherwise}.
\end{cases}
\]
Let $\pi$ be the natural projection of $G$ onto $G/\langle a\rangle\cong C_2$. Set
\[
(g_z,c_z)=\bigl((\pi(z),i\bmod2),c_z\bigr)
\in(C_2\oplus C_2)\times\mathbb R.
\]
Use the same rule for $b,c$ with the deviations obtained above.
For disjoint subsequences of $R$ with sums $z,z'$, at most two
of $z,z',z+z'$ are outer. If two are outer, then
$c_z+c_{z'}-c_{z+z'}\in[-6\delta,7\delta]$.
If none is outer, its absolute value is at most $6\delta$.
In both cases it is a multiple of $B$ and hence zero.
The two coordinates are therefore additive. Likewise $c_b+c_c$
is the deviation of $b+c$, since the difference is a multiple of
$B$ of absolute value at most $3\delta$.

Adding the chosen part of $bc$ to a subsum of $R$ gives
$|c_U|\le4\delta$ for every $U\mid T$. Thus $c_T=\delta$ and
every $a$-sum has $g_U=0$, since $B>7\delta$.
If $g_U=0$, then $\sigma(U)=c_Ua$ with $c_U\in\mathbb Z$
and $|c_U|<h$. All terms are outer, so $g_x\ne0$ for every term.
Equal first coordinates give second coordinates differing by
integers, and equal pairs determine the same element.
Finally $g_b\ne g_c=-g_c$, so Lemma~\ref{lem:weight}
gives the required contradiction.

\subsection{The case \texorpdfstring{$\ord(a)=n/4$}{ord(a) = n/4}}
\label{sec:order-quarter}

Suppose that $D=n/4$ and $h>6\delta$. Then $D=B=h+\delta$,
where $\delta$ is a positive integer by~\eqref{eq:excess}.
Let $\pi$ be the natural projection of $G$ onto
$G/\langle a\rangle\cong C_4$, extended to sequences term by term.
Since $D<2h$, we have $\langle a\rangle=[-h,h]a$.
The exclusions preceding~\eqref{eq:four} therefore give
$\supp(\pi(T))\subseteq\{1,2,3\}$.
If $U\mid T$ is an $a$-sum, then $\sigma(\pi(U))=0$.
By Lemma~\ref{lem:exchange}\partno{exchange:i}, no nonempty proper
subsequence of $U$ has sum in $\langle a\rangle$.
Thus $\pi(U)$ is minimal zero-sum over $C_4$.

For each $U\mid T$ with $\sigma(\pi(U))=0$, let $j(U)$ be the
unique integer in $[0,D-1]$ such that $\sigma(U)=j(U)a$.
In particular, $j(1)=0$ for the empty sequence and
$j(T)=D-h=\delta$ since $\sigma(T)=-ha$.
If $U$ is nonempty and proper in $T$, then
$\sigma(U)\notin[-h,0]a$, since otherwise adjoining at most
$h$ copies of $a$ to $U$ would give a nonempty proper zero-sum
subsequence of $S_*$. Hence $1\le j(U)\le\delta-1$ in this case.
For $U_1U_2\mid T$ with $\sigma(\pi(U_1))=\sigma(\pi(U_2))=0$,
we have $j(U_1U_2)=j(U_1)+j(U_2)$,
since the two sides are congruent modulo $D$ and
$j(U_1)+j(U_2)\le2\delta<D$.

Starting with $T$, repeatedly delete subsequences of the following
two types whenever possible.
\begin{enumerate}
    \item\label{remove:i} $x^d$, where $d=\ord(\pi(x))$.
    \item\label{remove:ii} $xy$, where $\pi(x)=1$, $\pi(y)=3$ and $j(xy)\ge2$.
\end{enumerate}
In \partno{remove:i}, since $j=j(x^d)$, so that $dx=ja$.
If $j<d$, then $1\le j<d\le4$ and $h>6\delta\ge6$ give
$h\ge2j$. Since $x$ occurs at least $d$ times in $S_*$,
Lemma~\ref{lem:move} allows us to replace $j$ copies of $a$
in $S_*$ by $d$ copies of $x$. This increases the length,
contrary to the choice of $S_*$. Hence $j(x^d)\ge d$.

Every deleted subsequence $U$ thus satisfies
$\sigma(\pi(U))=0$ and $|U|-j(U)\le0$.
Let $V$ be the sequence remaining when no further deletion is
possible. By additivity and~\eqref{eq:excess},
it follows that $\sigma(\pi(V))=0$, $|V|-j(V)\ge |T|-\delta\ge5$,
since $|T|-\delta$ is an integer at least $17/4$. In particular, $V$ is nonempty and
$|V|\ge6$, since $j(V)\ge1$.

Write $\pi(V)=1^p\,2^{q'}\,3^r$,
choosing the generator of $C_4$ so that $p\ge r$.
The absence of subsequences of type \partno{remove:i} gives
$\mathsf{v}_x(V)\le3$ if $\pi(x)\in\{1,3\}$ and
$\mathsf{v}_x(V)\le1$ if $\pi(x)=2$.

Consider a progression $z+[0,h]a$ meeting $\supp(V)$.
Let $x=z+ia$ be its last term in $\supp(V)$, with $i$ maximal.
By Lemma~\ref{lem:exchange}, an $a$-sum in $T$ through $x$
contains all earlier occurrences from $V$ in this progression.
Since
\[
1\le\frac{D}{h+1}<\frac76,\qquad
K=\left\lfloor\frac{4D}{h+1}\right\rfloor=4,
\]
there are at most three earlier occurrences. If $\pi(x)=1$ or $3$,
the progression therefore contains at most six terms of $V$.
If $\pi(x)=2$, there is at most one earlier occurrence, since a
minimal zero-sum sequence over $C_4$ contains at most two copies
of $2$. The progression then contains at most two terms of $V$.
Counting over the $D$ starting points in each coset as in
Lemma~\ref{lem:progressions}, we obtain
\[
p,r\le\left\lfloor\frac{6D}{h+1}\right\rfloor\le6,\qquad
q'\le\left\lfloor\frac{2D}{h+1}\right\rfloor\le2.
\]
Moreover, $p+q'+r\ge6$, and $p-r+2q'\equiv0\pmod4$.

\smallskip
\noindent\textbf{Case 1.} $r>0$.
For every $xy\mid V$ with $\pi(x)=1$ and $\pi(y)=3$, we have
$j(xy)=1$ by the absence of subsequences of type \partno{remove:ii}.
Thus $x+y=a$. Fixing $y$ shows that all terms with image $1$
are equal, and fixing $x$ gives the same conclusion for image $3$.
Hence $1\le r\le p\le3$.
If $q'=1$, the congruence forces $(p,r)=(3,1)$, contrary to
$|V|\ge6$. Thus $q'\in\{0,2\}$ and $p=r$.
Pair each term with image $1$ with a term with image $3$.
If $q'=2$, pair the remaining two terms as well.
Each resulting pair $U$ satisfies $\sigma(\pi(U))=0$ and
$j(U)\ge1$. Hence
\[
|V|-j(V)\le p+\frac{q'}2\le4,
\]
a contradiction.

\smallskip
\noindent\textbf{Case 2.} $r=0$.
The bounds $p\le6$, $q'\le2$, $p+q'\ge6$ and the congruence
$p+2q'\equiv0\pmod4$ leave only $(p,q')=(4,2)$ and $(6,1)$.
In the first case the four terms with image $1$ and the two terms
with image $2$ form two subsequences whose images each sum to zero.
Thus $j(V)\ge2$ and $|V|-j(V)\le6-2=4$, a contradiction.

In the second case write $V=x_1\cdots x_6y$, where
$\pi(x_i)=1$ for $1\le i\le6$ and $\pi(y)=2$.
Since $|V|-j(V)\ge5$, we have $j(V)\le2$.
For any distinct $i,k$, both $x_ix_ky$ and its complement in
$V$ have sum zero after projection. Hence
\begin{center}
	$2\ge j(V)=j(x_ix_ky)+j\bigl(V(x_ix_ky)^{-1}\bigr)\ge1+1$.
	
\end{center}
Thus $j(x_ix_ky)=1$ and $x_i+x_k+y=a$, for $1\le i<k\le6$.

For any distinct $i,j$, choose $k\notin\{i,j\}$ and subtract
$x_j+x_k+y=a$ from $x_i+x_k+y=a$ to get $x_i=x_j$.
All six terms are therefore equal, contrary to
$\mathsf{v}_{x_1}(V)\le3$. This excludes $D=n/4$ when $h>6\delta$.

\subsection{Finite verification}
\label{sec:finite}

\noindent
\textbf{Remaining range.}
Lemma~\ref{lem:large-orders} and the arguments in
Sections~\ref{sec:full-order}\textendash{}\ref{sec:order-quarter} establish
Proposition~\ref{prop:pair} whenever
$n\geq800$ or $9h>2n$.
Since $|S|\leq n$, we have $17\leq4|S|-n\leq3n$,
which implies $n\geq6$.
It therefore remains to perform an exhaustive
computer search in the range $6\leq n\leq799$, and $9h\leq2n$.
If no counterexample exists in this range,
then Proposition~\ref{prop:pair} holds for all
group orders.red by the preceding arguments.
We accomplish this by an exhaustive computer search.

\medskip
\noindent
\textbf{Necessary conditions.}
Since $L=\lfloor n/4\rfloor+5$. A counterexample would yield a
terminal unsplittable minimal zero-sum sequence $S_*=a^hT$ as
in~\eqref{eq:reduction}, with $|S_*|\ge L$ and $|\supp(S_*)|\ge4$.
By the argument preceding~\eqref{eq:four}, there must be
$b,c\in\supp(T)$ such that $b-c\notin[-h,h]a,\qquad b+c\notin[-h,h]a$.
Lemma~\ref{lem:multiplicity} and~\eqref{eq:four} give
\[
\begin{gathered}
D\mid n,\qquad 3\le h<D,\qquad 1\le q\le\min\{h,23,2K-1\},\\
4(h+1)\le n,\qquad
\frac nD\left\lfloor\frac D{h+1}\right\rfloor\ge4.
\end{gathered}
\]
We search for sequences satisfying these necessary conditions.
The tests need not exclude every sequence that admits a further
replacement.

We perform an exhaustive computer search for sequences
satisfying the above necessary conditions.
Since a branch is discarded only when a necessary
condition for a terminal counterexample fails,
no possible counterexample is excluded.
The exhaustive search over all $794$ group orders
in the remaining range found no counterexample.

This completes the proof of Proposition~\ref{prop:pair}.
\hfill$\square$

\subsection{The structure of \texorpdfstring{$\supp(T)$}{the support of T}}

The following lemma is obtained by adapting the arguments
of Savchev and Chen
\cite[Section~6.1, Claim~1.2, and Section~6.2,
Claims~2.1\textendash{}2.4]{SC}. For the first case see also
Chen~\cite[Section~4.2, Claim~2]{Chen22}.
We formulate explicitly the condition on pairs of terms required in their arguments.

\begin{lemma}\label{lem:classes}
	Suppose that for all $x,y\in\supp(T)$ with
	$x-y\notin[-h,h]a$, we have $x+y\in[1,h]a$.
	Then the following statements hold.

	\begin{enumerate}
		
		\item\label{classes:i}
		If $x-y\in[-h,h]a$ for all
		$x,y\in\supp(T)$, then there exists
		$b\in\supp(T)$ such that
		\[
		\supp(T)\subseteq b-[0,h]a.
		\]
		
		\item\label{classes:ii}
		If $x-y\notin[-h,h]a$ for some
		$x,y\in\supp(T)$, then there exist
		$z,c\in\supp(T)$ such that
		\[
		z-c\notin[-h,h]a,\qquad z+c=a,
		\]
		and
		\[
		\supp(T)\setminus\{c\}
		\subseteq z+[0,h-1]a.
		\]
		
	\end{enumerate}
\end{lemma}

\begin{proof}
	\partno{classes:i} Clearly, all elements of $\supp(T)$
	lie in the same coset of $\langle a\rangle$.
	Suppose that $\supp(T)\nsubseteq b-[0,h]a$
	for every $b\in\supp(T)$.
	
	In the cyclic order induced by addition of $a$,
	the distance between any two consecutive elements
	of $\supp(T)$ is at most $h$.
	Indeed, if $x$ and $y=x+sa$ are consecutive with
	$h<s<D$, then $y-x\in[-h,h]a$ implies $D-s\leq h$.
	Hence $
	\supp(T)
	\subseteq x-[0,D-s]a
	\subseteq x-[0,h]a,
	$
	a contradiction.
	
	By Lemma~\ref{lem:exchange}, choose an $a$-sum $U\mid T$.
	Applying Lemma~\ref{lem:exchange}\partno{exchange:ii} successively to the preceding
	elements in the cyclic order gives $U=T$.
	Thus $0=\sigma(S_*)=ha+\sigma(T)=(h+1)a$.
	Since $h<D$, we have $D=h+1$.
	Therefore, $b-[0,h]a=b+\langle a\rangle$,
	a contradiction.
	
	\medskip
	\noindent
	\partno{classes:ii} Consider all pairs $z,c\in\supp(T)$ with
	$z-c\notin[-h,h]a$. Such pairs exist by hypothesis, and
	Proposition~\ref{prop:pair} gives $z+c=ra$ for some $r\in[1,h]$.
	Choose a pair for which $r$ is minimal.
	By Lemma~\ref{lem:exchange}\partno{exchange:i}, no $a$-sum can contain $zc$
	as a proper subsequence.
	
	since
	\[
	\begin{aligned}
		B&=\{x\in\supp(T):
		x-c\notin[-h,h]a\},\\
		C&=\{x\in\supp(T):
		x-z\notin[-h,h]a\}.
	\end{aligned}
	\]
	
	If $t\in B\cap C$, then
	$t+c,t+z\in[1,h]a$ by hypothesis,
	implying $z-c\in[-h,h]a$, a contradiction.
	If $t\in\supp(T)\setminus(B\cup C)$,
	then $t-z,t-c\in[-h,h]a$. Their coefficients cannot have the
	same sign, since otherwise $z-c\in[-h,h]a$.
	After interchanging $z$ and $c$ if necessary, $t=z+sa$ and $c=t+ua$ for some $s,u\in[1,h]$.
	By Lemma~\ref{lem:exchange}, an $a$-sum through $c$ exists.
	
	By Lemma~\ref{lem:exchange}, there exists an
	$a$-sum $U\mid T$ containing $c$.
	Since $t=c-ua$ and $z=t-sa$, applying
	Lemma~\ref{lem:exchange}\partno{exchange:ii}
	successively, we obtain $t\mid U$ and $z\mid U$.
	Thus $ztc\mid U$.
	Hence $zc$ is a nonempty proper subsequence of $U$
	with $\sigma(zc)=ra\in[1,h]a$, contradicting
	Lemma~\ref{lem:exchange}\partno{exchange:i}.
	Hence $B\cap C=\varnothing$ and
	$B\cup C=\supp(T)$.
	
	For every $x\in B$, the minimality of $r$ gives
	$x+c=sa$ for some $s\in[r,h]$.
	Subtracting $z+c=ra$ gives $x=z+(s-r)a$. By symmetry,
	$B\subseteq z+[0,h-r]a$, and $C\subseteq c+[0,h-r]a$.
	Suppose that $|B|,|C|\geq 2$.
	Choose $b\in B\setminus\{z\}$ and
	$d\in C\setminus\{c\}$.
	By Lemma~\ref{lem:exchange}, there exist $a$-sums $U,V$
	containing $b,d$, respectively.
	Since $b-z,d-c\in[1,h-r]a$, Lemma~\ref{lem:exchange}\partno{exchange:ii} gives
	$\mathsf{v}_z(U)=\mathsf{v}_z(T)$, and
	$\mathsf{v}_c(V)=\mathsf{v}_c(T)$.
	
	If $U$ contains $y\in C$, then either $y=c$ or
	$y-c\in[1,h-r]a$. In both cases $c\mid U$, by
	Lemma~\ref{lem:exchange}\partno{exchange:ii} in the latter case, so that
	$zc$ is a proper subsequence of $U$,
	a contradiction.
	By symmetry,
	$\supp(U)\subseteq B$, and $\supp(V)\subseteq C$.

	Thus $UV\mid T$.
	Let $R=UV(zc)^{-1}$.
	Then $bd\mid R$ and $\sigma(R)=(2-r)a$.
	If $r\geq 2$, then $a^{r-2}R$ is a nonempty proper
	zero-sum subsequence of $S_*$, a contradiction.
	If $r=1$, then $\sigma(R)=a$ and Lemma~\ref{lem:exchange}\partno{exchange:ii}
	gives $\mathsf{v}_z(R)=\mathsf{v}_z(T)$, contrary to
	$\mathsf{v}_z(R)=\mathsf{v}_z(T)-1$.
	
	Hence, after interchanging $z$ and $c$ if necessary, $C=\{c\}$.
	By Lemma~\ref{lem:exchange}, there is an $a$-sum $U$ containing $c$.
	If $U=c^k$, then $a=kc$ and $2\le k\le\mathsf{v}_c(S_*)<\ord(c)$,
	contrary to Lemma~\ref{lem:short}. Thus $U$ contains some $x\in B$.
	If $x\ne z$, then $x-z\in[1,h-r]a$, so $z\mid U$
	by Lemma~\ref{lem:exchange}\partno{exchange:ii}. In either case $zc\mid U$.
	Lemma~\ref{lem:exchange}\partno{exchange:i} now forces $U=zc$. Hence $z+c=a$,
	and $r=1$ since $1\le r\le h<D$. Therefore
	$\supp(T)\setminus\{c\}=B\subseteq z+[0,h-1]a$.
	
\end{proof}

\section{The structure of terminal sequences and the group order}\label{sec:shape}

In this section, we determine the structure of terminal
sequence $S_*$ when $|\supp(S)|\geq4$.
Using Lemma~\ref{lem:classes}, we first obtain a unified
representation of such sequences and derive the algebraic
relations among their terms.
We then use these relations to determine the group order and prove that the subsequence $|U|=3$.
Finally, we establish the minimal zero-sum property of the sequences in case~\family{C} of Theorem~\ref*{thm:main}.

\begin{lemma}\label{lem:shape}
    Let $S$ be an unsplittable minimal zero-sum sequence over $G=C_n$
    satisfying $|S|>\lfloor n/4\rfloor+4$ with $|\supp(S)|\ge4$.
    Write $S_*=a^hT$ as in~\eqref{eq:reduction}.
    Then there exist $b\in\supp(T)$, a subsequence $U\mid T$ with
    $b\mid U$ and $\sigma(U)=a$, and integers $d,w\ge0$ such that,
    with $k=|U|$, then $S_*=a^h b^d Uc^w$, where
        $U=\prod_{i=1}^{k}(b-s_i a)$, and $c=(v+1)a-b$,
    where $s_1,\ldots,s_k$ are integers satisfying
    $ 3\le k\le K$, $0=s_1\le\cdots\le s_k=v\le h$, and $s_{k-1}\ge1$.
   
    If $w=0$, at least two distinct positive integers occur among the
    $s_i$. If $w>0$, then $v<h$ and $c\notin\supp(U)$.
    Moreover, $\langle a,b\rangle=G$, 
    $kb=\left(1+\sum_{i=1}^{k}s_i\right)a$,
    and $\bigl(h+1+w(v+1)\bigr)a+(d-w)b=0$.
    
\end{lemma}

\begin{proof}
    By Lemma~\ref{lem:move}, the replacements preserve the support,
    so $|\supp(T)|=|\supp(S)|-1\ge3$.
    We apply Lemma~\ref{lem:classes} and distinguish
    the following two cases.

    \medskip
    \noindent\textbf{Case 1.} Suppose that $x-y\in[-h,h]a$ for all
    $x,y\in\supp(T)$. By Lemma~\ref{lem:classes}\partno{classes:i}, choose
    $b\in\supp(T)$ such that $\supp(T)\subseteq b-[0,h]a$. Since$
    w=0$, and $v=\max\{s\in[0,h]:b-sa\in\supp(T)\}$.
    
    By Lemma~\ref{lem:exchange}, choose $U\mid T$ with $b\mid U$
    and $\sigma(U)=a$. By part~\partno{exchange:ii} of that lemma,
    $U$ contains every term of $T$ different from $b$, counted with
    multiplicity. In particular, $U$ contains $b-va$ and at least
    one term $b-sa$ with $1\le s<v$, since $|\supp(T)|\ge3$.

    \medskip
    \noindent\textbf{Case 2.} Suppose that $x-y\notin[-h,h]a$ for some
    $x,y\in\supp(T)$. By Lemma~\ref{lem:classes}\partno{classes:ii}, choose
    $z,c\in\supp(T)$ such that
    $z-c\notin[-h,h]a$,  $z+c=a$,
    and $\supp(T)\setminus\{c\}\subseteq z+[0,h-1]a$.
    Let $v$ be the largest integer in $[0,h-1]$ for which
    $b=z+va\in\supp(T)\setminus\{c\}$. Since this set contains
    at least two distinct elements, $1\le v<h$. Thus $z=b-va$, $c=(v+1)a-b$, and
    $\supp(T)\setminus\{c\}\subseteq b-[0,v]a$.
    Since $w=\mathsf{v}_c(T)$. By Lemma~\ref{lem:exchange}, choose
    $U\mid T$ with $b\mid U$ and $\sigma(U)=a$. Part~\partno{exchange:ii}
    of that lemma shows that $U$ contains all occurrences in $T$
    of every value other than $b$ and $c$, in particular $z$.
    If $c\mid U$, then $zc$ is a proper subsequence of $U$ with
    sum $a$, contrary to Lemma~\ref{lem:exchange}\partno{exchange:i}.

    If $U$ had exactly one term different from $b$, then
    $U=b^tz$ for some $t\ge1$.
    Since $tb+z=a=z+c$, we would have $c=tb$.
    For $t=1$ this contradicts $b\ne c$, and for $t\ge2$ it
    contradicts Lemma~\ref{lem:short}, since
    $t\le\mathsf{v}_b(S_*)<\ord(b)$. Thus $U$ contains at least
    two terms different from $b$, counted with multiplicity.

    \medskip
    In both cases, since $d=\mathsf{v}_b(T)-\mathsf{v}_b(U)$.
    Then $T=b^dUc^w$, where we also set $c=(v+1)a-b$ when $w=0$.
   Writing the terms of $U$ as $b-s_i a$ in nondecreasing
   order of $s_i$ gives the desired representation of $S_*$. Since $b(b-va)\mid U$,
    we have $s_1=0$ and $s_k=v$. At least two terms of $U$ differ
    from $b$, so $k\ge3$ and $s_{k-1}\ge1$. The upper bound
    $k\le K$ follows from Lemma~\ref{lem:exchange}\partno{exchange:i}.

    By Lemma~\ref{lem:delete}, $\supp(S_*)$ generates $G$.
    Every term of $S_*$ belongs to $\langle a,b\rangle$, so $\langle a,b\rangle=G$.
   Finally,
    $a=\sigma(U)=kb-\left(\sum_{i=1}^{k}s_i\right)a$, and $0=\sigma(S_*)=(h+1)a+db+wc$.
    Substituting $c=(v+1)a-b$ gives the two asserted relations.
\end{proof}

 Next, we use the representation in Lemma~\ref{lem:shape} to determine the group order and prove that $k=3$.

Motivated by Lemma~\ref{lem:shape}, we first consider
a sequence over $G=C_n$ of the form
\[
S=a^H Bc^w,\qquad B=b^dU,\qquad
U=\prod_{i=1}^k(b-s_i a),\qquad c=(v+1)a-b,
\]
where $d,w\ge0$, $k\ge3$ and $0=s_1\le\cdots\le s_k=v\le H$
are integers with $v\ge1$. Set
\[
P=1+\sum_{i=1}^k s_i,\qquad E=k(v+1)-P,\qquad J=H+1+w(v+1).
\]
No length restriction is needed until Lemma~\ref{lem:length-three}.

\subsection{Subsequence coordinates}

In this section only, $\ell=d+k$ denotes $|B|$. Let $\eta_1\le\cdots\le\eta_\ell$ be obtained
by adjoining $d$ zeros to $s_1,\ldots,s_k$. Thus
$B=\prod_{r=1}^{\ell}(b-\eta_r a)$. For $0\le j\le\ell$, set
\[
L_j=\sum_{r=1}^{j}\eta_r,\qquad
U_j=\sum_{r=\ell-j+1}^{\ell}\eta_r,\qquad L_0=U_0=0.
\]
Assign the vectors $(1,0)$, $(-\eta_r,1)$ and $(v+1,-1)$ to the
displayed occurrences of $a$, $b-\eta_r a$ and $c$, respectively.
A subsequence has coordinates $(x,y)$ if its assigned vectors sum
to $(x,y)$. Its sum in $G$ is then $xa+yb$.

We next determine the set of all possible coordinates
of subsequences of $S$. This description will be used
to determine the group order and establish the
minimality of $S$.

\begin{lemma}\label{lem:coordinates}
	Let $S=a^HBc^w$ be as above. For fixed $0\le i\le w$
	and $0\le j\le\ell$, the subsequences containing exactly
	$i$ copies of $c$ and $j$ terms of $B$ have second coordinate
	$y=j-i$, and their first coordinates fill the integer interval $[(v+1)i-U_j,\,(v+1)i+H-L_j]$.
	Let $F_0=(X,Y)=(J-P,\ell-w)$ be the coordinate vector of $S$.
	Then the set of all subsequence coordinates, including that
	of the empty subsequence, is
	\[
	\mathcal Z=\{(x,y)\in\mathbb Z^2:
	-w\le y\le\ell,\ A(y)\le x\le B_0(y)\},
	\]
	where
	\[
	A(y)=
	\begin{cases}
		-(v+1)y,&-w\le y\le0,\\
		-U_y,&0\le y\le\ell,
	\end{cases}
	\qquad B_0(y)=X-A(Y-y).
	\]
	After linear interpolation, $A$ is convex and $B_0$ is concave.
\end{lemma}

\begin{proof}
	Choosing $i$ copies of $c$, a set $I$ of $j$ positions
	in $B$ and $m$ copies of $a$ gives
	\[
	(x,y)=\left((v+1)i+m-\sum_{r\in I}\eta_r,\ j-i\right),
	\qquad 0\le m\le H.
	\]
	For each $I$, varying $m$ gives an integer interval of width $H$.
	Any two choices of $I$ can be connected by changing one
	position at a time. Each change shifts the interval
	by at most $v\le H$. Since the extreme sums are $L_j$
	and $U_j$, the first assertion follows.
	
	For fixed $y$, we have $j=y+i$ and
	$\max\{0,-y\}\le i\le\min\{w,\ell-y\}$.
	Increasing $i$ and $j$ by one shifts the left and right
	endpoints by $v+1-\eta_{\ell-j}$ and $v+1-\eta_{j+1}$,
	respectively. Both increments lie in $[1,H+1]$.
	Since each interval has width at least $H$,
	no integer is missed.
	
	The least feasible value of $i$ gives $A(y)$.
	Taking complementary subsequences gives
	$B_0(y)=X-A(Y-y)$.
	
	Finally, the slopes of $A$ are $-(v+1)$ on the negative
	part and $-\eta_\ell,\ldots,-\eta_1$ on the positive part.
	They are nondecreasing. Hence $A$ is convex and $B_0$
	is concave.
\end{proof}

\subsection{The exact group order}

Define a homomorphism $\varphi$ from $\mathbb Z^2$ to $G$ by
$\varphi(x,y)=xa+yb$, and let $\lambda_1=(-P,k)$, $ \lambda_2=(J,d-w)$, then $\Lambda=\mathbb Z\lambda_1+\mathbb Z\lambda_2$.

\begin{lemma}\label{lem:exact-order}
    Every coset of $\Lambda$ in $\mathbb Z^2$ has a representative
    in $\mathcal Z$. If $\langle a,b\rangle=G$, $\sigma(U)=a$
    and $S$ is a minimal zero-sum sequence, then
    $\ker\varphi=\Lambda$ and
    \begin{equation}\label{eq:det}
        n=[\mathbb Z^2:\Lambda]
        =|\det(\lambda_1,\lambda_2)|
        =kJ+P(d-w)=k(H+1)+dP+wE.
    \end{equation}
\end{lemma}

\begin{proof}
    Since $s_1=0$, we have $P\le1+(k-1)v$ and hence
    $E\ge k+v-1>0$. Thus
    \[
    -\det(\lambda_1,\lambda_2)
    =kJ+P(d-w)=k(H+1)+dP+wE>0.
    \]
    In particular, the two vectors are linearly independent.
    Subtracting integer multiples of them, we can represent every
    coset by an integer point $
    (x,y)=s\lambda_1+t\lambda_2$, where $ 0\le s,t<1$.

    Since $U_k=P-1$, Lemma~\ref{lem:coordinates} gives
    $A(k)=1-P$. Also $F_0=\lambda_1+\lambda_2$, so
    \[
    B_0(d-w)=X-A(k)=J-1.
    \]
    Thus $\lambda_1$ lies one unit to the left of its row of $\mathcal Z$,
    and $\lambda_2$ lies one unit to the right of its row.
    The other two vertices $0$ and $F_0$ belong to $\mathcal Z$.

    The point $(x,y)$ is a convex combination of
    $0,\lambda_1,\lambda_2,F_0$ with respective weights are $(1-s)(1-t)$, $s(1-t)$, $(1-s)t$, and $st$.
    In particular, $-w\le y\le\ell$. The function $x-A(y)$ is
    concave and is nonnegative at all four vertices except
    $\lambda_1$, where it equals $-1$. Similarly, $x-B_0(y)$ is
    convex and is nonpositive at all four vertices except
    $\lambda_2$, where it equals $1$. Hence
   $ x-A(y)\ge-s(1-t)>-1$,
    and $x-B_0(y)\le(1-s)t<1$.
   
    Since $x$,$  A(y)$ and $B_0(y)$ are integers, we obtain
    $A(y)\le x\le B_0(y)$. By Lemma~\ref{lem:coordinates},  this proves the first assertion.

    Now $\sigma(U)=a$ and $\sigma(S)=0$ give $kb=Pa$ and
    $Ja+(d-w)b=0$, so $\Lambda\subseteq\ker\varphi$.
    If the inclusion were strict, a nonzero coset in
    $\ker\varphi/\Lambda$ would have a representative in $\mathcal Z$.
    It would correspond to a zero-sum subsequence that is neither
    empty nor full, since $0,F_0\in\Lambda$. This contradicts
    minimality. Thus $\ker\varphi=\Lambda$. As $\varphi$ is
    surjective, the first isomorphism theorem and
    Lemma~\ref{lem:index} give~\eqref{eq:det}.
\end{proof}

\subsection{The length of the subsequence through \texorpdfstring{$b$}{b}}

\begin{lemma}\label{lem:length-three}
   Let $S$ and $S_*=a^hb^dUc^w$ be as in
   Lemma~\ref{lem:shape}.
    Then $k=|U|=3$. In particular, for some $1\le u\le v\le h$,
    \[
    \begin{aligned}
        S_*&=a^h b^{d+1}(b-ua)(b-va)\bigl((v+1)a-b\bigr)^w,\\
        3b&=(u+v+1)a,\\
        n&=3(h+1)+d(u+v+1)+w(2v+2-u).
    \end{aligned}
    \]
    Here $u<v$ if $w=0$, and $v<h$ if $w>0$.
\end{lemma}

\begin{proof}
    By Lemma~\ref{lem:shape}, $k\ge3$, $\sigma(U)=a$ and
    $\langle a,b\rangle=G$. Apply Lemma~\ref{lem:exact-order} to
    $S_*$ with $H=h$. Since $|S_*|=h+k+d+w$ and
    $4|S_*|-n\ge4|S|-n\ge17$, equation~\eqref{eq:det} gives
    \[
    (k-4)h+d(P-4)+w(E-4)\le3k-17.
    \]

    Suppose that $k\ge4$. We have $E\ge k+v-1\ge4$, and
    $h\ge3$ by Lemma~\ref{lem:multiplicity}. If $P\ge4$, the
    left side is at least $3(k-4)>3k-17$, a contradiction.
    Since $s_{k-1}\ge1$, we must have $P=3$. Thus
    $s_1=\cdots=s_{k-2}=0$, and $ s_{k-1}=s_k=1$,
    then $ U=b^{k-2}(b-a)^2$.
    The same inequality now gives
    $d\ge(k-4)h+w(E-4)-3k+17\ge5$.
    Hence, $kb=3a$, $h=\mathsf{h}(S_*)\ge\mathsf{v}_b(S_*)\ge d+k-2\ge k+3\ge7$.
   
    In particular, $\mathsf{v}_b(S_*)\ge k$ and
    $\mathsf{v}_a(S_*)=h\ge6$. Lemma~\ref{lem:move} therefore
    allows us to replace three copies of $a$ by $k$ copies of $b$.
    This increases the length by $k-3>0$, contradicting the
    choice of $S_*$. Hence $k=3$.

    Since $u=s_2$. Then $U=b(b-ua)(b-va)$, and the restrictions on
    $u,v$ follow from Lemma~\ref{lem:shape}. Substituting
    $P=u+v+1$ and $E=2v+2-u$ into $kb=Pa$ and~\eqref{eq:det}
    gives the remaining assertions.
\end{proof}

We now prove the sufficiency of the conditions in family~\family{C} of Theorem~\ref{thm:main}.

For the rest of the argument for family~\family{C}, we write
$q=d+1$ for the exponent of $b$ in~\eqref{eq:C}. For $S_*$
this is $\mathsf{v}_b(S_*)$, which need not equal $\mathsf{h}(T)$.
With $H$ in place of $h$, we now have
\[
P=u+v+1,\qquad E=2v+2-u,\qquad
J=H+1+w(v+1),\qquad d=q-1.
\]
For any sequence of the form~\eqref{eq:C} satisfying~\eqref{eq:Corder},
substitution of $|S|=H+d+w+3$ gives
\begin{equation}\label{eq:Ccut}
	4|S|-n=H+9-d(P-4)-w(E-4).
\end{equation}

\begin{lemma}\label{lem:Cminimal}
    Let $S$ be a sequence over $C_n$ of the form
    \[
    S=a^H b^q(b-ua)(b-va)c^w,\qquad c=(v+1)a-b,
    \]
    where $q\ge1$, $w\ge0$ and $1\le u\le v\le H$, with $u<v$
    if $w=0$ and $v<H$ if $w>0$. Suppose that
    $\sigma(S)=0$, $\langle a,b\rangle=C_n$ and that
    \eqref{eq:Crel} and~\eqref{eq:Corder} hold.
    Then $S$ is a minimal zero-sum sequence. Moreover,
    \[
    |\supp(S)|=
    \begin{cases}
        5,&\text{if }u<v\text{ and }w>0,\\
        4,&\text{otherwise}.
    \end{cases}
    \]
\end{lemma}

\begin{proof}
    Let $d=q-1$, $P=u+v+1$ and $J=H+1+w(v+1)$.
    Since $b+(b-ua)+(b-va)=a$, the equality $\sigma(S)=0$
    gives $Ja+(d-w)b=0$. Thus
   $
    \lambda_1=(-P,3)$ and $\lambda_2=(J,d-w)$
  
    belong to the kernel of $\varphi(x,y)=xa+yb$.
    Let $\Lambda=\mathbb Z\lambda_1+\mathbb Z\lambda_2$.
    By Lemma~\ref{lem:index} and~\eqref{eq:Corder},
    \[
    [\mathbb Z^2:\Lambda]=3J+P(d-w)=n
    =[\mathbb Z^2:\ker\varphi],
    \]
    where the last equality follows from $\langle a,b\rangle=C_n$.
    Hence $\ker\varphi=\Lambda$.

    Suppose that $S$ has a nonempty proper zero-sum subsequence.
    Its coordinate vector is $i\lambda_1+j\lambda_2$ for some
    $i,j\in\mathbb Z$. The complementary subsequence is also nonempty,
    proper and zero-sum. Since the full sequence has coordinate vector
    $F_0=\lambda_1+\lambda_2$, the complement has coefficients
    $1-i$ and $1-j$. Passing to the complement if necessary, we may
    assume $i\le0$.

    If $j\ge1$, the first coordinate satisfies
    $ -iP+jJ\ge J=H+w(v+1)+1$.
 
    This is impossible, since only the displayed copies of $a$ and $c$
    have positive first coordinate, and together they contribute
    $H+w(v+1)$. Thus $j\le0$.

    Consider the linear functional $\Phi(x,y)=2x+(2v+1)y$.
    On the vectors assigned to $a,b,b-ua,b-va,c$, respectively,
    its values are $2$, $2v+1$, $2(v-u)+1$, $1$, and $1$.
  
    Every nonempty subsequence therefore has strictly positive
    $\Phi$-value. On the other hand,
   $ \Phi(\lambda_1)=4v-2u+1>0$, and $
    \Phi(\lambda_2)=2(H+1)+(2v+1)d+w>0$.
    
    Since $i,j\le0$, we obtain $\Phi(i\lambda_1+j\lambda_2)\le0$,
    a contradiction. Thus $S$ is minimal zero-sum.

    None of $b,b-ua,b-va$ can equal $a$, since the other two terms
    would then sum to zero. Minimality also gives $\ord(a)>H$.
    Hence $b-ua$ and $b-va$ differ from $b$, and they coincide
    exactly when $u=v$.

    Suppose $w>0$. From $c+(b-va)=a$ we obtain $c\ne a$, since
    otherwise $b-va=0$. Comparing this identity with
    $b+(b-ua)+(b-va)=a$ gives $c=b+(b-ua)$.
    Thus $c=b$ or $c=b-ua$ would force $b-ua=0$ or $b=0$,
    respectively. If $c=b-va$, then $b-ua=-va$, so
    $a^v(b-ua)$ is a nonempty proper zero-sum subsequence.
    All these possibilities contradict minimality. The asserted
    support sizes follow.
\end{proof}

\begin{proposition}\label{prop:Ccover}
	Let $S$ be as in Lemma~5.5 and suppose that
	$|S|>\left\lfloor\frac{n}{4}\right\rfloor+4$.
	Then $S$ is an unsplittable minimal zero-sum sequence.
\end{proposition}

\begin{proof}
    By Lemma~\ref{lem:Cminimal}, $S$ is minimal zero-sum sequence. Thus
    $0\notin\Sigma(Sz^{-1})$ for every $z\in\supp(S)$.
    By Lemma~\ref{lem:delete}, it suffices to show that
    $|\Sigma(Sz^{-1})|=n-1$ for every $z\in\supp(S)$, or equivalently
    that $\Sig(Sz^{-1})=G$ for every such $z$.

    Let $t_1=u$, $t_2=v$ and $b_i=b-t_i a$ for $i=1,2$.
    Thus $S=a^Hb^qb_1b_2c^w$. When $u=v$, distinguish the two
    occurrences $b_1,b_2$ by their positions.
    By~\eqref{eq:Crel}, we have $b+b_1+b_2=a$.
    Hence $\sigma(S)=0$ gives $(H+1)a+(q-1)b+wc=0$.
    These relations and the definitions of $b_i$ and $c$ give
    \begin{align}
        a&=b+b_1+b_2,\qquad b=b_i+t_i a, \label{eq:swap1}\\
        b_i&=(H+1-t_i)a+qb+wc,\qquad
        b_i+c=(v-t_i+1)a, \label{eq:swap2}\\
        c&=b+b_1=va+b_1+b_2. \label{eq:swap3}
    \end{align}

    A representation of $g$ is a subsequence of $S$ with sum $g$.
    An occurrence is available if the representation does not use it.
    We use~\eqref{eq:swap1}\textendash{}\eqref{eq:swap3} to change a representation
    without changing its sum or exceeding any multiplicity in $S$.

    \medskip
    \noindent\textbf{Case 1.} We prove $|\Sigma(Sa^{-1})|=n-1$.
    First we show that $\Sig(Sa^{-1})=\Sig(S)$.
    Fix $g\in\Sig(S)$. We need only consider a representation
    using all $H$ copies of $a$.
    If a copy of $c$ is available and some $b_i$ is available, replace
    $a^{v-t_i+1}$ by $b_ic$. If a copy of $c$ is available but both
    $b_1,b_2$ are used, replace $a^vb_1b_2$ by $c$ using~\eqref{eq:swap3}.
    These changes are possible since $1\le v-t_i+1\le v\le H$.

    Suppose now that all $w$ copies of $c$ are used. If a copy of $b$
    is available and some $b_i$ is used, replace $a^{t_i}b_i$ by $b$.
    If a copy of $b$ and both $b_1,b_2$ are available, replace
    $a$ by $bb_1b_2$.
    It remains to consider a representation using all $q$ copies of $b$
    as well. If some $b_i$ is available, replace
    $a^{H+1-t_i}b^qc^w$ by $b_i$ using~\eqref{eq:swap2}.
    Otherwise the representation is $S$ itself, and the empty
    subsequence represents $g=0$.

    Thus $\Sig(Sa^{-1})=\Sig(S)$. Appending the omitted $a$
    gives
    \[
    \Sig(Sa^{-1})+a\subseteq\Sig(S)=\Sig(Sa^{-1}).
    \]
    Translation preserves cardinality, so $\Sig(Sa^{-1})$ is a
    union of cosets of $\langle a\rangle$. Since $\langle a,b\rangle=G$
    and $3b\in\langle a\rangle$ by~\eqref{eq:Crel}, every coset is represented by one of
    $0,b,2b$. The sums $0,b,b+b_1=2b-ua$ belong to
    $\Sig(Sa^{-1})$ and represent these cosets. Hence
    $\Sig(Sa^{-1})=G$ and $|\Sigma(Sa^{-1})|=n-1$.

    For each remaining case, fix $g\in G$. By Case 1 we may start
    with a representation of $g$ using $x\le H-1$ copies of $a$.
    Write $y$ for the number of copies of $b$ in the representation.

    \medskip
    \noindent\textbf{Case 2.} We prove $|\Sigma(Sb^{-1})|=n-1$.
    Among the representations with $x\le H-1$, choose one using as
    many of the two positions $b_1,b_2$ as possible. We may assume $y=q$,
    since otherwise $g\in\Sig(Sb^{-1})$ already.
    If both positions are used, replace $bb_1b_2$ by $a$ using~\eqref{eq:swap1}.
    Otherwise choose an available $b_i$. If $x+t_i\le H$, replace
    $b$ by $a^{t_i}b_i$. If $x+t_i>H$, then
    $x\ge H+1-t_i\ge v-t_i+1$. 
    In this case no copy of $c$ can be available, since replacing
    $a^{v-t_i+1}$ by $b_ic$ would increase the number of used positions
    among $b_1,b_2$ while decreasing $x$. Hence all $w$ copies of $c$
    are used, and we can replace $a^{H+1-t_i}b^qc^w$ by $b_i$.
    Thus $g\in\Sig(Sb^{-1})$ in every case.

    \medskip
    \noindent\textbf{Case 3.} We prove $|\Sigma(Sb_i^{-1})|=n-1$ for $i=1,2$.
    Let $\{i,j\}=\{1,2\}$ and since $r=t_i$. Suppose that the prescribed
    position $b_i$ is used. If $b_j$ is available and
    $0\le x+t_j-r\le H$, replace $a^xb_i$ by $a^{x+t_j-r}b_j$.
    We may thus assume that this exchange is impossible.
    Also, whenever $y\ge1$ and both positions are used, we can
    replace $bb_1b_2$ by $a$, since $x\le H-1$.

    \smallskip
    \noindent\emph{If $x<r$,} replace $b_ic$ by $a^{v-r+1}$ whenever
    a copy of $c$ is used. The new number of copies of $a$ is at most
    $v\le H$. If no $c$ is used and $y=0$, replace $b_i$ by
    $a^{H+1-r}b^qc^w$, which is possible since $x+H+1-r\le H$.

    Suppose that no $c$ is used, $y\ge1$ and $b_j$ is available.
    Since $x+t_j-r<t_j\le H$, failure of the direct exchange gives
    $x+t_j<r$. Replace $b$ by $a^{t_j}b_j$. Both positions are now
    used, and the new number of copies of $a$ is still less than $r$.
    If a copy of $b$ remains, replace $bb_1b_2$ by $a$.
    Otherwise replace $b_i$ by $a^{H+1-r}b^qc^w$ as above.

    \smallskip
    \noindent\emph{If $x\ge r$,} replace $a^rb_i$ by $b$ when $y<q$.
    We are left with $y=q$ and $b_j$ available. The direct exchange
    can fail only if $x+t_j-r>H$, so
  $x\ge H+1-t_j+r$.
    If all $w$ copies of $c$ are used, replace $a^{H+1-t_j}b^qc^w$
    by $b_j$. At least $r$ copies of $a$ remain, and we can now
    replace $a^rb_i$ by $b$. If a copy of $c$ is available, replace
    $a^{v-t_j+1}$ by $b_jc$ and then $bb_1b_2$ by $a$.
    In all cases $g$ has a representation omitting the prescribed $b_i$.

    \medskip
    \noindent\textbf{Case 4.} Suppose $w>0$. We prove $|\Sigma(Sc^{-1})|=n-1$.
    Assume that all $w$ copies of $c$ are used. If $b_2$ is used,
    replace $b_2c$ by $a$. Hence we may assume that $b_2$ is available.

    First suppose that $b_1$ is also available. If $y<q$, replace
    $c$ by $bb_1$ using~\eqref{eq:swap3}. If $y=q$ and $x\le H-v$, replace $c$ by
    $a^vb_1b_2$. If $y=q$ and $x\ge H+1-v$, replace
    $a^{H+1-v}b^qc^w$ by $b_2$.

    Finally, suppose that $b_1$ is used. If $x\le H-v+u-1$, replace
    $b_1c$ by $a^{v-u+1}$. Otherwise $x\ge H-v+u\ge u$.
    When $y=q$, we have $x\ge H+1-v$, so we can again replace
    $a^{H+1-v}b^qc^w$ by $b_2$. When $y<q$, replace $a^ub_1$ by
    $b$. Both $b_1$ and $b_2$ are now available, reducing the
    problem to the preceding paragraph.

    \medskip
    We have proved that $|\Sigma(Sz^{-1})|=n-1$ for every
    $z\in\supp(S)$. Since $Sz^{-1}$ is zero-sum-free, it follows that
   $
    \Sigma(Sz^{-1})=G\setminus\{0\}$,
  for every $z\in\supp(S)$.
    By Lemma~\ref{lem:delete}, $S$ is unsplittable.
\end{proof}

Hence, Lemma~\ref{lem:Cminimal} and Proposition~\ref{prop:Ccover} prove the sufficiency of part~\family{C} of Theorem~\ref{thm:main}.

\section{Proof of the main theorem and its consequences}\label{sec:return}

Lemmas~\ref{lem:shape} and~\ref{lem:length-three} give the form of
the terminal sequence $S_*$ when $|\supp(S)|\ge4$. To recover $S$, the following lemma shows that the structure in \family{C} of Theorem~\ref{thm:main} is preserved under reverse replacements,
provided that the length condition is satisfied.

To complete the proof of the necessity of \family{C}
in Theorem~\ref{thm:main}, we show that the structure
in \family{C} is preserved under reverse replacements.

\begin{lemma}\label{lem:reverse}
	Let $S'$ be an unsplittable minimal zero-sum sequence
	over $C_n$ satisfying \family{C} of Theorem~\ref{thm:main}.
	Suppose that distinct $x,y\in\supp(S')$ and integers
	$s\ge t\ge1$ satisfy $sx=ty$, $\mathsf{v}_x(S')\ge2s$, and
	$\mathsf{v}_y(S')\ge t$.	
	If $S''=S'x^{-s}y^t$ satisfies
	$|S''|>\lfloor n/4\rfloor+4$, then $S''$ also satisfies
	\family{C} with the same parameters $a,b,u,v$.
\end{lemma}

\begin{proof}
    Write $S'=a^Hb^q(b-ua)(b-va)c^w$,
    where$c=(v+1)a-b$, let $P=u+v+1$, and $E=2v+2-u$. By Lemma~\ref{lem:move}, $S''$ is an unsplittable minimal zero-sum
    sequence with the same support as $S'$. In particular,
    $\sigma(S'')=0$ and $\langle a,b\rangle=G$.

    We first show that $t\ge2$. If $t=1$, then $y=sx$ and $s\ge2$
    since $x\ne y$. By minimality,
    $s\le\mathsf{v}_x(S')<\ord(x)$, so Lemma~\ref{lem:short} gives
    $s\ge\mathsf{v}_x(S')+2$, a contradiction. Thus $x$ occurs at
    least four times and $y$ at least twice.

    Let $M=\{a,b\}$ if $w=0$ and $M=\{a,b,c\}$ otherwise.
    By Lemma~\ref{lem:Cminimal}, the terms $b-ua$ and $b-va$ lie
    outside $M$ and coincide precisely when $u=v$. Hence $x\in M$.
    The only possibility for $y\notin M$ is $u=v$, $y=b-va$ and $t=2$.

    We construct a homomorphism $\psi$ from $G$ to $\mathbb Z/n\mathbb Z$ with
    $\psi(a)=3$ and $\psi(b)=P$. Fix a generator $g$ of $G$ and write
    $a=Ag$, $b=Bg$. Since $\langle a,b\rangle=G$, choose integers
    $\alpha,\beta$ with $\alpha A+\beta B\equiv1\pmod n$.
    Define $\psi(g)=3\alpha+P\beta\pmod n$. By~\eqref{eq:Crel},
    $PA\equiv3B\pmod n$, so
    $\psi(a)\equiv3(\alpha A+\beta B)\equiv3\pmod n$ and
    $\psi(b)\equiv P(\alpha A+\beta B)\equiv P\pmod n$.
    Also $\psi(c)\equiv3(v+1)-P=E\pmod n$.
    For $z\in M$, write $m_z$ for the positive integer $3$, $P$ or
    $E$ corresponding to $a$, $b$ or $c$, respectively.
    By~\eqref{eq:Corder} and $P\le2v+1<3(H+1)$,
   $3H<n$, $qP<n$ and $wE<n$.
    In particular, $0<s m_x\le\mathsf{v}_x(S')m_x/2<n/2$.

    If $y\notin M$, then $u=v$ and $w\ge1$. Applying $\psi$ to
    $sx=2(b-va)$ gives
    \[
    s m_x\equiv2(P-3v)=2(1-v)\pmod n.
    \]
    For $v=1$ the residue is zero. For $v\ge2$, we have $E=v+2$
    and $n\ge3(H+1)+v+2>4(v-1)$, so the least nonnegative residue
    is $n-2(v-1)>n/2$. Both cases contradict $0<s m_x<n/2$.

    Thus $x,y\in M$. Since $0<t m_y\le\mathsf{v}_y(S')m_y<n$,
    the congruence $s m_x\equiv t m_y\pmod n$ gives $s m_x=t m_y$.
    Writing $H',q',w'$ for the new exponents, we obtain
    $S''=a^{H'}b^{q'}(b-ua)(b-va)c^{w'}$, and
    $3H'+q'P+w'E=3H+qP+wE$.
    Adding $3-P$ to both sides yields
    $n=3(H'+1)+(q'-1)P+w'E$.
 The relation $3b=Pa$ is unchanged. Moreover, $q'\ge1$ and
    $w'=0$ if and only if $w=0$. It remains to check the bound on $v$.

    \smallskip
    \noindent\textit{\caseheading{} $u=v=1$.}
    Here $w>0$ and $H>1$. All three integers $m_a,m_b,m_c$ equal
    $3$, so $s=t$. If $x=a$, then $H'=H-s\ge s\ge2$.
    Otherwise $H'\ge H$. In either case $v<H'$.

    \smallskip
    \noindent\textit{\caseheading{} $v\ge2$.}
    If $w'=0$, then $u<v$ and the only possible pair of distinct
    terms in $M$ is $a,b$. Thus $q'\ge2$, since at least $s\ge2$
    copies of $b$ remain if $x=b$, and $q'=q+t$ if $y=b$.
    Hence $q'-1+w'\ge1$ in all cases.
    As in the derivation of~\eqref{eq:Ccut}, using the new order formula and $|S''|=H'+q'+w'+2$,
    we obtain
    \[
    \begin{aligned}
        17&\le4|S''|-n
        \le H'+9-(q'-1+w')(v-2),
    \end{aligned}
    \]
    where $P-4\ge v-2$ and $E-4\ge v-2$.
    Hence $H'\ge v+6$, which proves the required bound.
\end{proof}

\noindent\textbf{Proof of Theorem~\ref{thm:main}}
	Suppose that $S$ is an unsplittable minimal zero-sum
	sequence over $G=C_n$. Clearly, $\sigma(S)=0$.
	By Lemma~\ref{lem:delete}, we have
	$\langle\supp(S)\rangle=G$.
	Moreover, Lemma~\ref{lem:two} excludes the case
	$|\supp(S)|=2$. We consider the following three cases.
	
	\medskip
	\noindent\textbf{Case \family{A}.}
	Suppose that $|\supp(S)|=1$. Then $S=g^k$ for some
	$g\in G$ and some positive integer $k$.
	Since $\langle g\rangle=G$, we have $\ord(g)=n$.
	By minimality, $k=\ord(g)=n$. Hence $S=g^n$.
Conversely, if $S=g^n$ for a generator $g$ of $G$,
	then $S$ is a minimal zero-sum sequence and
	$\Sigma(Sg^{-1})=G\setminus\{0\}$.
	Thus $S$ is unsplittable by Lemma~\ref{lem:delete}.
	
	\medskip
	\noindent\textbf{Case \family{B}.}
	Suppose that $|\supp(S)|=3$. Write $S=a^Hb^qc^r$,
	where $a,b,c$ are pairwise distinct and
	$H\ge q\ge r\ge1$.
	By Proposition~\ref{prop:three},
	\eqref{eq:Brel} and~\eqref{eq:Border} hold for some
	integers $1\le p\le q$, $1\le t\le r$ and $1\le u\le H$.
	Since $4|S|-n\ge17$, Lemma~\ref{lem:Bbound} gives
	$r\le2$ and $pr\le4$. Hence $S$ satisfies \family{B}.
Conversely, suppose that $\sigma(S)=0$,
	$\langle\supp(S)\rangle=G$ and \family{B} holds.
	Since $a=pb+tc$, we have
	$\langle b,c\rangle=\langle a,b,c\rangle=G$.
	Thus Proposition~\ref{prop:three} implies that $S$
	is an unsplittable minimal zero-sum sequence.
	
	\medskip
	\noindent\textbf{Case \family{C}.}
	Suppose that $|\supp(S)|\ge4$.
	Consider the sequence of replacements
	\[
	S=S_0,\ S_1,\ldots,\ S_m=S_*
	\]
	defined in Section~\ref{sec:terminal}.
	By Lemma~\ref{lem:move}, each $S_i$ is an unsplittable
	minimal zero-sum sequence with the same support as $S$.
	By Lemma~\ref{lem:shape}, the terminal sequence $S_*$
	has the form
	$S_*=a^hb^dUc^w$, where $U=\prod_{i=1}^{k}(b-s_i a)$ and
	$c=(v+1)a-b$.
	Lemma~\ref{lem:length-three} gives $k=3$.
	Taking $u=s_2$, we obtain
	\[
	S_*=a^hb^{d+1}(b-ua)(b-va)c^w.
	\]
	Moreover, Lemma~\ref{lem:length-three} gives
	\eqref{eq:Crel} and~\eqref{eq:Corder}
	with $H=h$ and $q=d+1$, together with the required
	restrictions on $u,v$ and $w$.
	Thus $S_*$ satisfies \family{C}.
	
	It remains to show that $S$ also satisfies \family{C}.
	For each $1\le i\le m$, the replacement from $S_{i-1}$
	to $S_i$ exchanges $t$ copies of $y$ for $s$ copies
	of $x$, where $x\ne y$, $sx=ty$ and $s\ge t\ge1$.
	By Lemma~\ref{lem:move}, we have $
	\mathsf{v}_x(S_{i-1})\ge s$, and
	$\mathsf{v}_y(S_{i-1})\ge2t$.
	Hence, $\mathsf{v}_x(S_i)\ge2s$ and
	$\mathsf{v}_y(S_i)\ge t$.
	Since the replacements do not decrease the length,
	we have
	$|S_{i-1}|\ge|S|>\lfloor n/4\rfloor+4$.
	Applying Lemma~\ref{lem:reverse} successively for
	$i=m,\ldots,1$, with $S'=S_i$ and $S''=S_{i-1}$,
	we conclude that $S$ satisfies \family{C}.
Conversely, suppose that $\sigma(S)=0$,
	$\langle\supp(S)\rangle=G$ and \family{C} holds.
	Then $\langle a,b\rangle=\langle\supp(S)\rangle=G$.
	Lemma~\ref{lem:Cminimal} establishes the minimality
	of $S$ and the asserted cardinality of its support.
	Proposition~\ref{prop:Ccover} establishes its
	unsplittability.
	
	This completes the proof.
\hfill$\square$

Theorem~\ref{thm:main} gives a complete characterization of
unsplittable minimal zero-sum sequence $S$ over $C_n$ of  $|S|> \lfloor n/4\rfloor+4$. We now determine which
choices of the integer parameters in \family{B} and \family{C}
can be realized over $C_n$. The following proposition also
establishes uniqueness up to automorphisms of $C_n$ for each
fixed parameter tuple.

\begin{proposition}\label{prop:realizability}
	Fix $n\ge2$ and integer parameters satisfying the numerical
	conditions of Theorem~\ref{thm:main} in either \family{B} or
	\family{C}, including the corresponding order formula~\eqref{eq:Border} or~\eqref{eq:Corder} and
	$|S|> \lfloor n/4\rfloor+4$ with $|S|=H+q+r$ or $H+q+w+2$, respectively.
	Since
	\[
	M_B=\begin{pmatrix}
		pu-1 & tu+r+1-t\\
		pH+q & tH+r
	\end{pmatrix},
	\qquad
	M_C=\begin{pmatrix}
		-(u+v+1) & 3\\
		H+1+w(v+1) & q-1-w
	\end{pmatrix}.
	\]
	Let $M$ be the corresponding matrix.
	There exists an unsplittable minimal zero-sum sequence over $C_n$
	with the prescribed representation if and only if
	\[
	\gcd(M_{11},M_{12},M_{21},M_{22})=1.
	\]
	For fixed parameters, any two such representations differ by
	an automorphism of $C_n$.
\end{proposition}

\begin{proof}
	In \family{B}, since $a=pb+tc$ and substitute into the second
	relation in~\eqref{eq:Brel} and into $\sigma(S)=0$.
	In \family{C}, use~\eqref{eq:Crel} to simplify $\sigma(S)=0$.
	In either case the required relations become
	\[
	M\binom{\xi}{\eta}=\binom00,\qquad
	(\xi,\eta)=
	\begin{cases}
		(b,c)&\text{in \family{B}},\\
		(a,b)&\text{in \family{C}}.
	\end{cases}
	\]
	By~\eqref{eq:Border} or~\eqref{eq:Corder}, $\det M=-n$.
	Let $\Lambda$ be the subgroup of $\mathbb Z^2$ generated by the
	rows of $M$. By Lemma~\ref{lem:index}, $|\mathbb Z^2/\Lambda|=n$.
	Thus each generating solution induces an isomorphism $\theta$
	from $\mathbb Z^2/\Lambda$ onto $C_n$ given by
	\[
	\theta((i,j)+\Lambda)=i\xi+j\eta.
	\]
	Conversely, the images of the two standard basis classes under
	any such isomorphism form a generating solution. Composing one
	isomorphism with the inverse of another proves uniqueness up to
	automorphism.
	If a prime $\pi$ divided all four entries of $M$, then
	$\Lambda\subseteq\pi\mathbb Z^2$, so $\mathbb Z^2/\Lambda$
	would have the noncyclic quotient $(\mathbb Z/\pi\mathbb Z)^2$.
	This proves necessity.
	
	Conversely, suppose that the four entries are relatively prime.
	Write $R_1,R_2$ for the rows of $M$. For each prime $\pi\mid n$,
	at most one residue of $m$ modulo $\pi$ satisfies
	$R_1+mR_2\equiv(0,0)\pmod\pi$, since two such residues would
	force both rows to vanish modulo $\pi$.
	By the Chinese remainder theorem, choose $m\in\mathbb Z$ such that
	\[
	(x,y)=R_1+mR_2,\qquad \gcd(x,y,n)=1.
	\]
	Fix a generator $g$ of $C_n$ and set $(\xi,\eta)=(yg,-xg)$.
	This pair generates $C_n$. The row $(x,y)$ annihilates the pair,
	and so does $R_2$, since $\det((x,y),R_2)=-n$.
	Hence both original relations hold.
	
	In \family{B}, since $a=pb+tc$. As in the proof of
	Proposition~\ref{prop:three}, the kernel of
	the homomorphism defined by $\varphi(i,j,k)=ia+jb+kc$ contains the lattice of
	Lemma~\ref{lem:three-lattice}. The two subgroups of $\mathbb Z^3$
	have index $n$ by generation and the determinant calculation in
	Lemma~\ref{lem:three-lattice} together with~\eqref{eq:Border}, respectively.
	Hence they coincide, then Lemma~\ref{lem:three-lattice}(i) gives minimality even
	before distinctness is known. If $a=b$ or $a=c$, cancelling one
	copy of that term from $a=pb+tc$
	gives a nonempty proper zero-sum subsequence. If $b=c$,
	the same follows from $b=ua+(r+1-t)c$.
	Thus $a,b,c$ are pairwise distinct.
	In \family{C}, Lemma~\ref{lem:Cminimal} gives the asserted
	support size. Theorem~\ref{thm:main} now applies in both cases.
\end{proof}

 \smallskip
\noindent\textbf {Proof of Corollary~\ref{cor:length}}
We apply Theorem~\ref{thm:main}. Write $\ell=|S|$ and let $g$ generate $C_n$.
In \family{A} we need $3n\ge17$, or $n\ge6$.
In \family{B}, Lemma~\ref{lem:Bbound} gives
$n\ge2(\ell-1)$ for $r=1$ and
$n\ge3(\ell-2)\ge2(\ell-1)$ for $r=2$.
In \family{C} \eqref{eq:Corder} gives
\[
n-3(\ell-2)=(q-1)(u+v-2)+w(2v-u-1).
\]
Both terms are nonnegative, and for five support elements
$w\ge1$ and $2v-u-1\ge2$. This proves the upper bounds.
The lower bound follows from $|S|>\lfloor n/4\rfloor+4$. For support
size one, $g^n$ works for every $n\ge6$. We now show that there
are no gaps in the other three ranges.

Three support elements.
For $2(\ell-1)\le n\le4\ell-17$ take
\[
S=\begin{cases}
(-g)^{\ell-3}\bigl((\ell-2)g\bigr)^2\bigl((1-\ell)g\bigr),
& n\le3(\ell-2),\\
(-g)^{\ell-5}\bigl((\ell-3)g\bigr)^3\bigl((2-\ell)g\bigr)^2,
& n>3(\ell-2).
\end{cases}
\]
In these two cases $r=1,2$, respectively. Set $p=t=1$,
$q=r+1$, $H=\ell-2r-1$, $u=n-(r+1)(\ell-r)+1$.
For $r=1$, $1\le u\le\ell-3$, and for $r=2$,
$2\le u\le\ell-10$. In each case $H\ge q$ and $1\le u\le H$.
The three displayed values satisfy $a=b+c$ and $ua+rc-b=-ng$.
The total sum is zero, $a$ generates $C_n$, and
\eqref{eq:Border} reduces to $n=(r+1)(\ell-r)+u-1$.
To see that the three values are distinct, the absolute differences
of their displayed integer coefficients are $\ell-r$, $\ell-r-1$
and $2(\ell-r)-1$. All lie strictly between $0$ and $n$.
Thus part~\family{B} of Theorem~\ref{thm:main} applies.

Four and five support elements.
For every length in the respective intervals of Corollary~\ref{cor:length}, take
\begin{align*}
|\supp(S)|=4:\qquad
&S=(3g)^{4\ell-n-9}(4g)^{n-3\ell+7}g(-2g),\\
|\supp(S)|=5:\qquad
&S=(3g)^{4\ell-n-8}(4g)^{n-3\ell+5}g(-2g)(5g).
\end{align*}
In both cases take $a=3g$, $b=4g$, $u=1$, $v=2$, and $w=0,1$, respectively.
The exponent of $3g$ is at least eight and that of $4g$ is
positive. The displayed coefficients sum to $n$ with multiplicity,
and~\eqref{eq:Corder} reads $n=3(H+1)+4(q-1)+5w$, as required.
Moreover, $b-a=g$ and $3b=4a$, so generation and~\eqref{eq:Crel}
hold. Part~\family{C} of Theorem~\ref{thm:main} now applies.

Finally, for three support elements, $2(\ell-1)\le n\le4\ell-17$
gives $\ell\ge8$ and hence $n\ge14$. For four and five support
elements, respectively, $3(\ell-2)\le n$ and $3\ell-4\le n$ give
$\ell\ge11$ and $\ell\ge13$ when combined with $n\le4\ell-17$.
Thus $n\ge27$ and $n\ge35$, respectively. The constructions with
$(n,\ell)=(14,8),(27,11),(35,13)$ attain these orders.
\hfill$\square$

 \bigskip
\noindent\textbf{Proof of Corollary~\ref{cor:original-height}}
The least lengths for the four support sizes are $6,8,11,13$,
respectively, by Corollary~\ref{cor:length} and its proof.
For a singleton support $\mathsf{h}(S)=\ell$. For three support elements,
Lemma~\ref{lem:Bbound} gives $r\le2$, and $r=2$ requires
$3(\ell-2)\le n\le4\ell-17$, hence $\ell\ge11$.
The two larger multiplicities sum to $\ell-r$, so their maximum
is at least $\lceil(\ell-r)/2\rceil$.

To attain the bound take $r=1$ for $8\le\ell\le10$ and $r=2$
for $\ell\ge11$. Since $j=\ell-r$, $n=(r+1)j$,
$q=\lfloor j/2\rfloor$ and $H=j-q$. For a generator $g$ take
\[
c=jg,\qquad a=sg,\qquad b=a-c,\qquad S=a^H b^q c^r ,
\]
where $s\equiv q+1\pmod{r+1}$ and $\gcd(s,j)=1$.
For $r=1$ take $s=q+1$, since $j=7,8,9$.
For $r=2$ choose the representative in $\{-1,1,3\}$.
If $s=3$, then $q\equiv2\pmod3$ and neither $2q$ nor $2q+1$
is divisible by three. Thus $a,c$ generate $C_n$.
They are distinct since $j\nmid s$, and $b=a-c$ differs from both
$a$ and $c$ because $c\ne0$ and $a\notin\langle c\rangle$.
We have $a=b+c$, $b=a+rc$, and
$\sigma(S)=(s-q+r)c=0$. Formula \eqref{eq:Border} holds with
$p=t=u=1$, and $4\ell-n=(3-r)\ell+r(r+1)\ge17$.
Thus~\family{B} gives a sequence of height $H=\lceil j/2\rceil$.

In \family{C}, removing the two displayed occurrences $b-ua,b-va$
leaves at most three values, giving $|S|\le3\mathsf{h}(S)+2$.
With five support elements, $u<v$, $v\ge2$, $w\ge1$.
Equation~\eqref{eq:Ccut} implies $H\ge8+w$, since $P\ge4$
and $E\ge5$. Hence $\mathsf{h}(S)\ge9$ and
$|S|=H+q+w+2\le3\mathsf{h}(S)-6$.

For equality with four support elements, prescribe a length
$\ell\ge11$, take $j=\ell-2$, let $g$ generate $C_{3j}$ and since
$z=jg$. With $q=\lfloor(j+1)/3\rfloor$, take
\[
S=g^{j-2q}(g+z)^q(g-z)^q z^2.
\]
Here $a=g$, $b=g+z$, $c=g-z$, $H=j-2q$ and $w=q$.
Since $j\ge9$, we have $H\ge3$. Also $3z=0$, so $\sigma(S)=jg+2z=0$
and $3b=3a$. The order in~\eqref{eq:Corder} is $3j$, and
$4\ell-3j=j+8\ge17$. This is~\family{C} with $u=v=1$.
The three exponents outside
$\langle z\rangle$ differ by at most one, so
$\mathsf{h}(S)=\lceil j/3\rceil$.

For equality with five support elements and $\ell\ge13$, since
\[
H=\max\{9,\lceil(\ell+6)/3\rceil\},\quad
q=\min\{H,\ell-H-3\},\quad w=\ell-H-q-2.
\]
Then $q\ge1$ and $1\le w\le H-8$. Indeed, if $q<H$ then $w=1$,
and otherwise $w=\ell-2H-2\le H-8$.
For $n=3(H+1)+4(q-1)+5w$ and a generator $g$ of $C_n$ take
\[
S=(3g)^H(4g)^qg(-2g)(5g)^w .
\]
As in  this Section, this is~\family{C} with
$a=3g$, $b=4g$, $u=1$ and $v=2$. Indeed,
$4\ell-n=H+9-w\ge17$ by~\eqref{eq:Ccut}. Since $q,w\le H$,
the height is exactly $H$.
\hfill$\square$

\bigskip
\noindent\textbf{Remark.}\label{rem:admissible}
	Following Chen~\cite[Definition~2]{Chen22}, a sequence $S$
	over a finite abelian group $G$ is called \emph{admissible}
	if there exists $x\in\supp(S)$ such that, with
	$k=\mathsf{v}_x(S)$ and $V=Sx^{-k}\ne1$,
	\[
	y-z\in[-k,k]x,
	\qquad\text{for all }y,z\in\supp(V).
	\]
	Equivalently, the arithmetic progressions $y+[0,k]x$,
	where $y\in\supp(V)$, intersect pairwise, since
	$[0,k]-[0,k]=[-k,k]$.
	
	In \family{C} of Theorem~\ref{thm:main}, if $w=0$,
	then each arithmetic progression $y+[0,H]a$ with
	$y\in\supp(Sa^{-H})$ contains $b$.
	Hence $S$ is admissible.
	
	On the other hand, every unsplittable minimal zero-sum
	sequence in Theorem~\ref{thm:main} with five distinct
	terms is nonadmissible. Indeed, by \family{C}, we have
	\[
	S=a^Hb^q(b-ua)(b-va)c^w,\qquad c=(v+1)a-b,
	\]
	where $1\le u<v<H$, $w\ge1$ and $3b=(u+v+1)a$.
	For distinct $x,y\in\supp(S)$, minimality and
	Lemma~\ref{lem:short} give
	$y\notin[-k,k]x$, where $k=\mathsf{v}_x(S)$.
	
	Suppose that $S$ is admissible with respect to $x$.
	If $k=1$, the four remaining distinct terms lie in a
	translate of $\{-x,0,x\}$, a contradiction.
	Thus $x\notin\{b-ua,b-va\}$.
	The identities $(b-ua)-c=-b$ and $c-a=-(b-va)$
	exclude $x=a$ and $x=b$, respectively.
	
	Hence $x=c$. Since $b-(b-va)=va$, admissibility gives
	$va=jc$ for some $j\in[-w,w]$.
	Combining this with $3c=(2v+2-u)a$, we obtain
	\[
	va=jc,\qquad (v+2-u)a=(3-j)c.
	\]
	For $1\le m\le H$, any equality $ma=tc$ with
	$t\ge-w$ implies $t\ge2$. Indeed, if $t\le0$,
	then $a^mc^{-t}$ is a nonempty proper zero-sum
	subsequence of $S$, while $t=1$ contradicts
	$c\notin[-H,H]a$.
	Since $1\le v+2-u\le H$ and $j,3-j\ge-w$,
	we obtain $j\ge2$ and $3-j\ge2$, a contradiction.
	
	Chen~\cite[Theorem~2]{Chen22} characterized admissible
	unsplittable minimal zero-sum sequences over finite
	abelian groups without any length restriction.
	Thus Theorem~\ref{thm:main} also covers nonadmissible
	unsplittable minimal zero-sum sequences over $C_n$
	of length greater than $\lfloor n/4\rfloor+4$.

\section{Concluding remarks}

 In this paper, we give a complete characterization of
unsplittable minimal zero-sum sequences $S$ over a finite
cyclic group $C_n$ satisfying
$|S|>\lfloor n/4\rfloor+4$.
In particular, we show that
$|\supp(S)|\in\{1,3,4,5\}$ and determine the precise
structure of such sequences for each possible support size.

Our approach combines replacement operations, estimates
for subsequence sums, arithmetic progressions and integer
lattices. A key step is to establish a restriction on
pairs of terms in the terminal sequence, which enables
us to determine the structure of sequences with at least
four distinct terms.

We also characterize unsplittable minimal zero-sum
sequences with exactly three distinct terms without
imposing any length restriction. Furthermore, we determine
all possible lengths and establish sharp lower bounds
on the maximum multiplicity for each possible support size.
We show that every sequence with five distinct terms
in Theorem~\ref{thm:main} is nonadmissible in the sense
of Chen~\cite{Chen22}.

It would be interesting to investigate whether the
length condition in Theorem~\ref{thm:main} can be
further weakened and to determine the additional
structures that may arise for shorter sequences.

\section*{Declarations}

 During the preparation and revision of this manuscript, generative AI tools were used to assist with literature searches, comparisons with related work, exploration and refinement of proof strategies, construction of examples, and revision of the exposition. The authors have independently reviewed and verified the mathematical statements, proofs, and references. The authors assume responsibility for all content.

\medskip

\section*{Acknowledgements}
 The research of Pingzhi Yuan is partially supported by
the National Natural Science Foundation of China
(Grant Nos.~12571003 and 12171163).

\end{document}